\documentclass[11pt]{amsart}

\usepackage[T1]{fontenc}
\usepackage{lmodern}
\usepackage{amssymb,mathtools}
\usepackage{microtype}
\usepackage[left=2.5cm,right=2.5cm,top=2.5cm,bottom=2.5cm]{geometry}
\usepackage{needspace}
\usepackage[hidelinks]{hyperref}
\hypersetup{pdftitle={Isochronous Hamiltonian centers, boundary cycles, and the monodromy of a polynomial pencil},
  pdfauthor={Guangfeng Dong, Changjian Liu, and Jiazhong Yang},
  pdfsubject={Polynomial Hamiltonian systems and monodromy}}

\newcommand{\Q}{\mathbb{Q}}
\newcommand{\C}{\mathbb{C}}
\newcommand{\R}{\mathbb{R}}
\newcommand{\Z}{\mathbb{Z}}
\DeclareMathOperator{\Res}{Res}
\DeclareMathOperator{\im}{im}
\DeclareMathOperator{\id}{id}

\newcommand{\doi}[1]{\href{https://doi.org/#1}{doi:\nolinkurl{#1}}}

\newtheorem{theorem}{Theorem}[section]
\newtheorem{lemma}[theorem]{Lemma}
\newtheorem{proposition}[theorem]{Proposition}
\newtheorem{corollary}[theorem]{Corollary}
\theoremstyle{definition}
\newtheorem{example}[theorem]{Example}
\theoremstyle{remark}

\makeatletter
\renewcommand{\subsection}{%
  \@startsection{subsection}{2}{\z@}%
    {.8\baselineskip\@plus .3\baselineskip}%
    {.35\baselineskip}{\normalfont\normalsize\bfseries}}
\renewcommand{\subsubsection}{%
  \@startsection{subsubsection}{3}{\z@}%
    {.7\baselineskip\@plus .25\baselineskip}%
    {.25\baselineskip}{\normalfont\normalsize\itshape}}
\makeatother

\title[Isochronous centers and the monodromy of a pencil]
{Isochronous Hamiltonian centers, boundary cycles, and the monodromy of a polynomial pencil}
\author{Guangfeng Dong}
\address{Department of Mathematics, Jinan University, Guangzhou 510632, China}
\email{donggf@jnu.edu.cn}

\author{Jiazhong Yang}
\address{School of Mathematical Sciences, Peking University, Beijing 100871, China}
\email{jyang@math.pku.edu.cn}

\begin{document}
\begin{abstract}
We study the time period of a vanishing cycle in a planar polynomial Hamiltonian differential system. When the period is single-valued, the span of the monodromy orbit of the cycle contains an invariant boundary class with the same period. This yields a representation by residue sums over complete puncture orbits, each term being polynomial in the energy. At an isochronous Morse point, the marked dual graph of the critical fiber determines a local boundary representative. If the cycle survives compactification, its period belongs to the rational span of the other node periods in its graph block, and a single monodromy operator produces translates whose intersection numbers with the original cycle grow linearly. In the compact null-homologous case the affine orbit is finite. For a real isochronous center, we prove that the two branches of the critical level belong to distinct conjugate polynomial components. If a real polynomial Hamiltonian of odd degree \(d\geq 3\) has a real isochronous center, then its leading homogeneous part must contain a real linear factor of multiplicity at least \((d+3)/2\). In a degree-twelve quadratic-like example the isochronous center is the sole singular point of its complex affine level, but its oval survives compactification and has the same period germ as a vanishing cycle at infinity.
\end{abstract}
\maketitle

\section{Introduction}\label{sec:introduction}

The two-dimensional Jacobian conjecture asks whether a polynomial map \(\Phi=(f,g)\colon\C^2\to\C^2\) with nonzero constant Jacobian determinant is necessarily a polynomial automorphism. Such a map is called a Keller map, and its determinant can be normalized to one by a linear change of target coordinates. For \(a\in\C^2\), the translated coordinates \((u,v)=\Phi-a\) then satisfy \(\mathrm{d}u\wedge\mathrm{d}v=\mathrm{d}x\wedge\mathrm{d}y\). Consider the Hamiltonian
\[
 H_{\Phi,a}=\tfrac12(u^2+v^2).
\]
At each point of \(\Phi^{-1}(a)\), \(u\) and \(v\) are local canonical coordinates in which the Hamiltonian system takes the form \(\dot u=-v,\ \dot v=u\). On a nearby regular level the time differential is \(\mathrm{d}z/(\mathrm i z)\), where \(z=u+\mathrm i v\) and \(\mathrm i^2=-1\). Its integral along the oriented core circle of the local smoothing is \(2\pi\). More generally, a complex Morse critical point is called \emph{isochronous} if the time period of its local vanishing cycle is constant.

In \cite[\S6, Proposition~6.1]{Gavrilov}, Gavrilov related the Jacobian conjecture to the fate of this vanishing cycle under compactification. If \(\Phi\) is a polynomial automorphism, then every regular fiber in this construction is isomorphic to a smooth affine conic whose smooth compactification is a projective line. If \(\Phi\) fails to be injective, then for a suitable choice of \(a\) the vanishing cycle survives in compact homology. Thus the conjecture is equivalent to compact null-homology for all the cycles arising from Keller maps in this way. For the corresponding problem on the real period annulus, see \cite{Sabatini} and \cite{LlibreRomanovski}.

For a real Keller map and a real target value \(a\), the Hamiltonian \(H_{\Phi,a}\) has even degree. This parity also enters a conjecture of Jarque and Villadelprat (\cite{JarqueVilladelprat}). For \(H\in\R[x,y]\) of total degree \(d\ge2\), write \(H_x,H_y\) for its partial derivatives and \(X_H=(-H_y,H_x)\) for its Hamiltonian vector field of degree \(d-1\). The conjecture asserts that if \(d\) is odd, then \(X_H\) has no real isochronous center.
The conjecture holds for Hamiltonian vector fields of degrees two and four. The quadratic case follows from the result for homogeneous nonlinearities of Gasull, Guillamon, Ma\~nosa and Ma\~nosas (\cite{GasullGuillamonManosaManosas}), and the quartic case is the main theorem of Jarque and Villadelprat (\cite{JarqueVilladelprat}). Chen, Romanovski and Zhang treated nonlinear terms of even degree (\cite{ChenRomanovskiZhang}). Cresson and Palafox obtained further families by imposing conditions on the degrees that occur (\cite{CressonPalafox}). For Hamiltonians quadratic in one variable, Cima, Ma\~nosas and Villadelprat characterized isochronicity in terms of the two inverse branches at the turning points (\cite{CimaManosasVilladelprat}). For the formulation in terms of the analytic involution interchanging these branches, see \cite{ChristopherGrauVilladelprat}. Christopher, Grau and Villadelprat subsequently described the algebraic restrictions on the defining polynomials and proved the even-degree conjecture throughout this class (\cite{ChristopherGrauVilladelprat}).

The residues of the time differential at the punctures of the compactified fiber carry information about the behavior of the system at infinity. We use them to study both the homology class of the center oval and the polynomial defining its critical level.
Given a nonconstant polynomial \(H\in\C[x,y]\) of degree \(d\), let \(L_h=H^{-1}(h)\) and, for each smooth affine fiber, let \(S_h\) denote the smooth compactification of \(L_h\), taken componentwise. The time differential on \(L_h\) takes the form
\[
 \omega_h=-\frac{\mathrm{d}x}{H_y}=\frac{\mathrm{d}y}{H_x}.
\]
The two expressions agree on their common domain because \(\mathrm{d}H\) vanishes along the fiber. Together they define a holomorphic form on \(L_h\) with \(\omega_h(X_H)=1\) and a meromorphic extension to \(S_h\). On a real oval oriented by the flow its integral yields the primitive period.

Let \(B\subset\C\) be the regular base, obtained by deleting the finitely many critical values and any further energies where the family of pairs \((S_h,L_h)\) degenerates at infinity. Over \(B\), the pairs \((S_h,L_h)\) form a locally trivial family and the punctures \(S_h\setminus L_h\) form a finite unramified covering of $B$. To obtain this family, we resolve the projective pencil defined by \(H\),
\[
\mathbb{P}^2\dashrightarrow\mathbb{P}^1,
\qquad [x:y:z]\longmapsto\left[z^{d}H\left(\frac xz,\frac yz\right):z^{d}\right],
\]
by point blowups at infinity. The resolution yields a proper morphism \(f\colon\mathcal X\to\mathbb P^1\) from a smooth rational surface to the projective line. Since point blowups preserve first rational cohomology, we have
 \(
\mathcal{H}^1(\mathcal{X},\mathbb Q)=\mathcal{H}^1(\mathbb{P}^2,\mathbb Q)=0.
\) For exceptional fibers of such pencils and for the topology of their ends, see
 \cite{MelleHernandezWall} and \cite{Neumann}, respectively.

Fix a regular base value \(b\in B\). For a coefficient field \(\mathbb F\in\{\Q,\C\}\), we use the following notation for the homology groups and the map between them,
\[
 A_{\mathbb F}=\mathcal{H}_1(L_b,\mathbb{F}),\qquad V_{\mathbb F}=\mathcal{H}_1(S_b,\mathbb{F}),\qquad
 j\colon A_{\mathbb F}\longrightarrow V_{\mathbb F},\qquad K_{\mathbb F}=\ker j,
\]
where \(\mathcal{H}_1\) denotes first singular homology and \(j\) is induced by inclusion. We call \(K_{\mathbb F}\) the boundary homology and write \(A,V,K\) when the coefficients are rational. For a class \(\alpha\in A_{\mathbb F}\), let \(\alpha_h\) denote its transport along a path from \(b\) to \(h\). Its time period
 \[
 I_\alpha(h)=\int_{\alpha_h}\omega_h
\]
defines a holomorphic germ at \(b\).

The fundamental group \(\Gamma=\pi_1(B,b)\) consists of homotopy classes of loops based at \(b\). It acts on these homology groups by monodromy, with \(M\alpha\) denoting transport around the loop class \(M\). We write \(\mathbb{F}[\Gamma]\) for the group algebra of \(\Gamma\) over \(\mathbb{F}\). Its elements are finite formal sums \(\sum_{M\in\Gamma}a_M M\), with \(a_M\in \mathbb{F}\), and its multiplication is the \(\mathbb{F}\)-bilinear extension of the group law. Extending the monodromy action \(\mathbb{F}\)-linearly, we set
\[
 W=\mathbb{F}[\Gamma]\gamma
   =\operatorname{span}_{\mathbb F}\{M\gamma:M\in\Gamma\}
 \qquad (\gamma\in A_{\mathbb F}).
\]
In particular, \(\Q[\Gamma]\gamma\) is the rational span of the monodromy orbit of \(\gamma\). A \emph{complete puncture orbit} is an orbit of \(\Gamma\) on \(S_b\setminus L_b\), continued as a set over \(B\). Its residue sum is the sum of the residues of \(\omega_h\) at the punctures in that set.

At a Morse critical point, the \emph{vanishing cycle} is the homology class of the oriented core circle of the local smoothing annulus, transported to \(L_b\) along a chosen path. A small oval at a nondegenerate real center represents such a class \(\gamma\). If the center is isochronous, then \(I_\gamma\) is a nonzero constant germ and remains the same under continuation along every loop in \(B\). The monodromy translates of the cycle itself, however, may have distinct compact classes.

\subsection*{Main results}

An isochronous center oval can survive compactification even when its period agrees with that of a boundary class. Our first result locates a boundary representative in the span of the monodromy orbit of the original cycle. For a complete puncture orbit \(\mathcal O\), set
\[
 R_{\mathcal O}(h)=\sum_{q\in\mathcal O_h}\Res_q\omega_h,
\]
where \(\mathcal O_h\) denotes its set of punctures on \(S_h\).

\begin{theorem}[Global representation of a single-valued period]\label{thm:boundary}
Suppose the period \(I_\gamma\) of a class \(\gamma\in A_{\mathbb F}\) is single-valued on \(B\). Then its orbit span \(W=\mathbb{F}[\Gamma]\gamma\) contains a monodromy-invariant class \(k\in W\cap K_{\mathbb F}\) with \(I_k=I_\gamma\). In particular,
\[
 I_\gamma(h)=2\pi\mathrm i\sum_{\mathcal O}a_{\mathcal O}R_{\mathcal O}(h),
 \qquad a_{\mathcal O}\in \mathbb{F} ,
\]
and each orbit sum is a polynomial in \(h\).

If \(H\) is real and \(\gamma\) is the vanishing cycle of a real isochronous center, oriented by the flow, then its primitive period on a nearby real interval is a rational linear combination of \(-4\pi\operatorname{Im}R_{\mathcal O}(h)\), with one orbit chosen from each pair of distinct complex conjugate orbits.
\end{theorem}

For an isochronous center, the existence of a pole with nonzero residue on the generic fiber was established in \cite[Theorem~1.1]{DongLiuYang}. Theorem~\ref{thm:boundary} identifies a boundary representative in the orbit span of the specified cycle under the sole assumption that its period is single-valued. It also determines the dependence of the individual orbit sums on the energy. The proof in Section~\ref{subsec:proof-global} applies equally to polynomial one-forms.
We use semisimplicity on compact homology, where the invariant-cycle theorem determines the fixed cohomology (\cite{Deligne,NeumannNorburyMonodromy}). On affine homology, however, the monodromy representation need not be semisimple \cite[Theorem~3.1]{BaillyMaitre}.
For polynomial one-forms, polynomiality of single-valued periods was established for hyperelliptic pencils by Gavrilov and Pakovich (\cite{GavrilovPakovich}). Muci\~no-Raymundo and Rebollo-Perdomo proved polynomiality for every polynomial-form period when the underlying primitive polynomial has trivial global monodromy (\cite{MucinoRaymundoRebolloPerdomo}).

The global representative need not be unique. Once a path from the base point to a neighborhood of the critical value \(h_0\) has been fixed, local monodromy singles out a boundary class by prescribing its difference from the vanishing cycle. After a finite base change \(h=h_0+t^m\) and a modification, the compact central fiber is reduced and nodal, and the punctures extend to disjoint sections through smooth points. We use a \emph{marked semistable model} of this kind that retains the chosen Morse neck, with node thickness as in Section~\ref{subsec:marked}. Its dual graph has one vertex for each component of the normalization and one edge for each node. Two edges belong to the same \emph{graph block} if they are equivalent under the relation generated by lying on a common simple cycle. A loop is a cycle of length one, two parallel edges form a cycle of length two, and each bridge forms a block by itself. Let \(T\) be monodromy on affine homology around one positive turn of the parameter \(t\).
For the vanishing cycle \(\gamma\in A\) of a specified Morse point, we take \(W=\Q[\Gamma]\gamma\) and write \(N_A=T-\id_A\) for the local variation. Here and below \(\id\) denotes the identity on the space in question.

\begin{theorem}[Local representation and compact null-homology]\label{thm:local-main}
There is a unique \(v\in N_AW\subseteq \operatorname{im}N_A\) such that \(jv=j\gamma\). The boundary class
\[
 \kappa_\gamma=\gamma-v\in W\cap K
\]
is unchanged on passing to a further positive power of \(T\).

Suppose, in addition, that the Morse point is isochronous. Then \(I_{\kappa_\gamma}=I_\gamma\), and \(j\gamma\ne0\) if and only if the constant germ \(I_\gamma\) belongs to the rational span of the period germs of the other nodes in the graph block of the chosen node. The span of an empty set is understood to be zero.
\end{theorem}

The weighted Laplacian equation \eqref{eq:graph-laplacian} on the marked dual graph determines both the variation \(v\) and the coefficients of the puncture classes in \(\kappa_\gamma=\gamma-v\). Their expressions appear in \eqref{eq:graph-boundary}.
The cycle and cut projections of a weighted graph occur in the theory of metric graphs (\cite{deJongShokrieh}), and monodromy imposes linear relations among periods near nodal differentials (\cite{Benirschke}). The global residue condition enters the characterization of smoothable limiting differentials in \cite{BainbridgeChenGendronGrushevskyMoellerAbelian}. Here the graph computes a boundary class on the nearby affine fiber. The projection onto the graph cycle space controls which other node periods enter the relation at the chosen node.

The boundary representative accounts for the value of the integral, although the cycle itself may still have infinitely many continuations. The intersection form distinguishes the two possibilities using only the translates of the prescribed cycle.

\begin{theorem}[The monodromy orbit of a Morse vanishing cycle]\label{thm:orbit-intersections}
Let \(\gamma\) be the oriented vanishing circle of a finite Morse point. Then the following four conditions are equivalent.
\begin{enumerate}
\item[\rm(i)] \(j\gamma=0\).
\item[\rm(ii)] The global monodromy orbit of \(\gamma\) in \(A\) is finite.
\item[\rm(iii)] The global monodromy orbit of \(j\gamma\) in \(V\) is finite.
\item[\rm(iv)] \(\langle\gamma,M\gamma\rangle=0\) for every \(M\in\Gamma\).
\end{enumerate}
If \(j\gamma\ne0\), there exist \(G\in\Gamma\) and an integer \(c\ge1\) such that
\[
       |\langle\gamma,G^k\gamma\rangle|=kc \qquad(k\ge1).
\]
If, in addition, the Morse point is isochronous, then for the same \(G\) and every \(k\geq1\), the class \(G^k\gamma-\gamma\) has identically zero time period and nonzero intersection with \(\gamma\).
\end{theorem}

A monodromy translate meeting the original oval already appears in Gavrilov's proof for good polynomials with simple singularities \cite[proof of Theorem~4.1]{Gavrilov}. Here the sum of the local Picard--Lefschetz variations also allows for other nodes at the same energy, including nodes at infinity. The equivalences hold for any finite Morse point. For an isochronous center the last assertion describes what the constant period fails to detect when the oval survives compactification.

When a power of the original local monodromy acts by a single transvection, one can test compact null-homology without computing the dual graph. Gavrilov used the period of a single transvection in the proof of \cite[Theorem~4.1]{Gavrilov}. More precisely, he proved that the vanishing cycle of an isochronous Morse point is zero in compact homology if it is the only singularity on its critical level and the polynomial is good with only simple singularities (of type ADE). Here \emph{good} means that every finite level is \emph{regular at infinity}. A finite value $h_0$ is {regular at infinity} if there are a disk $U$
about $h_0$ and a compact set $\mathcal K_0\subset\C^2$ for which there is a
diffeomorphism
\(
 H^{-1}(U)\setminus \mathcal K_0\simeq U\times(L_{h_0}\setminus \mathcal K_0)
\)
under which \(H\) becomes the projection onto \(U\) (\cite{Gavrilov}). For the relation between bifurcation values at infinity and asymptotic critical values, see \cite{JelonekKurdyka}.
The contribution of singularities at infinity also enters the numerical criterion for topological equivalence obtained by Bodin and Tib\u{a}r (\cite{BodinTibar}).

Compact semisimplicity allows us to pass from the orbit of the chosen cycle to the full compact homology.

\begin{theorem}[An isolated transvection]\label{thm:transvection}
Suppose a positive power of the affine local monodromy at the energy of a Morse point with vanishing cycle \(\gamma\) acts by
\[
 \alpha\longmapsto\alpha+c\langle\alpha,\gamma\rangle\gamma,
 \qquad \alpha\in A,\quad c\in\Q\setminus\{0\}.
\]
If the point is isochronous, then \(j\gamma=0\).
\end{theorem}

\begin{corollary}[Additional unibranch singularities]\label{cor:unibranch}
Suppose $h_0$ is regular at infinity and the finite critical points on
$L_{h_0}$ consist of the chosen Morse point and finitely many isolated
analytically unibranch singularities.
If the Morse point is
isochronous, then $j\gamma=0$.
\end{corollary}

Corollary~\ref{cor:unibranch} requires regularity at infinity only at the center energy. Other finite singularities on this same level are allowed, provided they are isolated and analytically unibranch. Their local actions on first homology have finite order. A suitable power of monodromy therefore isolates the transvection at the center.

The example in Section~\ref{subsec:elliptic-example} explains why control at infinity matters. A real polynomial Hamiltonian quadratic in \(y\) has an isochronous center as the sole singular point of its complex affine critical level. Nevertheless, the vanishing cycle is nonzero in the homology of the nearby compact elliptic fiber. Besides the center node, the compact model acquires a second node from infinity at that same energy. With compatible orientations, the two necks have the same period germ, realizing the relation in Theorem~\ref{thm:local-main}.

Suppose now that the two branches of a critical level at a Morse point belong to the same irreducible component. An arc joining their preimages in its normalization produces a cycle that crosses the corresponding neck once. The resulting variation has the following consequence for the real polynomial defining the level.

\begin{theorem}[Factorization of the critical level at a real isochronous center]\label{thm:same-component}
If the two local branches at a finite Morse point lie on the same irreducible component of its complex critical level, then \(\kappa_\gamma=0\) and the period \(I_\gamma\) of its vanishing cycle cannot be a nonzero constant.

If a real polynomial Hamiltonian \(H\)
has a real isochronous center \(p\) at which \(H\) attains a local minimum,
then there are distinct conjugate irreducible factors \(P,\overline P\in\C[x,y]\) and a polynomial \(R\in\R[x,y]\) such that
\[
 H-H(p)=P\overline P R,\qquad P(p)=0,\qquad R(p)>0 .
\]

\end{theorem}
If \(H\) has a local maximum at \(p\), a similar conclusion follows by changing the sign of \(H\).
Writing \(P=P_1+\mathrm iP_2\) with \(P_1,P_2\in\R[x,y]\), one has \(H-H(p)=(P_1^2+P_2^2)R\),
whose quadratic part at \(p\) is \(R(p)((\mathrm dP_1|_p)^2+(\mathrm dP_2|_p)^2)\). Positive definiteness forces \(R(p)>0\) and the two differentials to be linearly independent. In addition, \(\deg R=\deg H-2\deg P\) is positive and odd when \(\deg H\) is odd.

For cubic Hamiltonian vector fields, the classification of Cima, Ma\~nosas and Villadelprat (\cite[Theorem~E]{CimaManosasVilladelprat}) already yields a representation of the normalized Hamiltonian as a sum of two polynomial squares. See also \cite[Theorem~2]{LlibreRomanovski}. In the quadratic-like class the discriminant condition of \cite[Theorem~A]{ChristopherGrauVilladelprat} accounts for the conjugate factors. Our Theorem~\ref{thm:same-component} separates the two branches on the global algebraic curve without a degree or normal-form hypothesis.

The two components through the center may still be joined away from it, as in Example~\ref{ex:elliptic}. Thus the factorization in Theorem~\ref{thm:same-component} alone does not decide whether the oval separates the nearby compact fiber. In odd degree this question can be settled by considering the real points at infinity.

\begin{proposition}[Real ovals in odd degree]\label{prop:real-ovals}
Let \(H\in\R[x,y]\) have odd degree. Every oval of a generic real level \(H=h\) is nonseparating on the connected component of \(S_h\) containing it.

In particular, if \(X_H\) has a real isochronous center with vanishing cycle \(\gamma\), then the monodromy orbit of \(j\gamma\) is infinite and \(I_\gamma\) belongs to the rational span of the period germs of the other nodes in the graph block of the center node.
\end{proposition}

The first author stated in \cite[Theorem~1.6]{DongPreprint} that, in odd degree, the oval of a real isochronous center represents a nonzero homology class on the projective closure. The argument in \cite[\S6]{DongPreprint} uses a second real branch tending to infinity. If the generic complex fiber is disconnected, one must still show that such a branch lies on the component containing the oval. We verify this on the normalization for every oval, independently of its period.

We next consider the multiplicities of the linear factors of the highest homogeneous part \(H_d\).

\begin{theorem}[The multiplicity of a real direction at infinity]\label{thm:odd-degree}
If a real polynomial Hamiltonian of odd degree \(d\geq 3\) has a real isochronous center, then \(H_d\) must have a real linear factor of multiplicity at least \((d+3)/2\).
\end{theorem}

A pole of the time differential at infinity already requires a direction of multiplicity at least \(d/2\) (see \cite[\S4, proof of Theorem~1.2]{DongLiuYang}).
For real \(H\) of odd degree, such a direction has multiplicity at least \((d+1)/2\). It is unique, since two such multiplicities would exceed \(d\), and conjugation therefore fixes it. The additional assertion of Theorem~\ref{thm:odd-degree} is the exclusion of this first integer. At the borderline \(r=(d+1)/2\), a complete puncture orbit can contribute to the real center period only if its residue sum has nonzero imaginary part. The first energy-dependent coefficient in a Puiseux expansion satisfies a polynomial equation. If the polynomial has degree at least two, Vi\`ete's formula makes the sum of these coefficients constant on the orbit, so the sum of their derivatives, and hence of the residues, vanishes. In the linear case an unramified puncture has real residue. At a ramified puncture with nonreal residue, the conjugate puncture supplies enough further roots to contradict the order prescribed by differentiation of the fiber equation.

This paper is organized as follows.
Section~\ref{sec:preliminaries} develops the topological and local analytic facts used in Section~\ref{sec:proofs} to prove the results stated in the introduction. Section~\ref{sec:consequences} studies the constraints imposed by period coordinates, ramification and cancellation among residues. Section~\ref{sec:examples} opens with the elliptic pencil in which the finite center and a neck at infinity have the same period.

\section{Preliminaries}\label{sec:preliminaries}

\subsection{Affine and compact homology}\label{sec:affine-compact}

For the time differential \(\omega_h\),
all zeros and poles of its meromorphic extension to \(S_h\) lie at the punctures.
Filling these punctures induces the monodromy-equivariant surjection \(j\colon A_{\mathbb F}\to V_{\mathbb F}\). For a puncture \(q\in S_b\setminus L_b\), let \(c_q\) be the class of a small positively oriented circle about \(q\). These classes generate \(K_{\mathbb F}\), subject to the single relation
\[
 \sum_{q\in S_b^{(i)}\setminus L_b}c_q=0
\]
on each connected component \(S_b^{(i)}\) of \(S_b\). Monodromy permutes the \(c_q\), so its image on \(K_{\mathbb F}\) is finite. The intersection pairing on \(A_{\mathbb F}\) is the pullback of the compact intersection pairing on \(V_{\mathbb F}\) and has radical \(K_{\mathbb F}\). We use the same notation \(\langle\,\cdot,\cdot\,\rangle\) for both pairings.

The smooth proper family over \(B\) has semisimple monodromy on \(V_{\mathbb F}\) (\cite[Theorem~(4.2.6)]{Deligne}). The global invariant-cycle theorem (\cite[Theorem~(4.1.1)(ii)]{Deligne}) identifies the fixed subspace of the dual representation with the image of restriction from the smooth projective total space. Since \(\mathcal X\) is rational, this yields
\begin{equation}\label{eq:compact-invariants}
 (V_{\mathbb C}^{*})^\Gamma
   =\operatorname{im}\bigl(\mathcal{H}^1(\mathcal X,\mathbb C)
                  \longrightarrow \mathcal{H}^1(S_b,\mathbb C)\bigr)=0.
\end{equation}
Here \(V_{\C}^{*}=\mathcal{H}^1(S_b,\C)\), and the superscript \(\Gamma\) denotes the fixed subspace. The same vanishing holds over \(\Q\). Both assertions apply to smooth proper families with possibly disconnected fibers. For a related application to primitive polynomial pencils, see \cite[\S3, proof of Proposition~3.1]{NeumannNorburyMonodromy}.

For any \(\mathbb{F}\)-linear \(\Gamma\)-module \(U\), let
\[
 U_\Gamma=U\big/\operatorname{span}_{\mathbb F}
          \{(M-\id)u:M\in\Gamma,\ u\in U\}
\]
denote its space of coinvariants. A period germ unchanged by continuation around every loop therefore induces a linear period map on the coinvariants of its orbit span.

This observation reduces the search for a boundary class with the prescribed period to finding one with the prescribed image in \(W_\Gamma\). Since the translates of \(\gamma\) span \(W\) and all have the same image \([\gamma]\) in this quotient, we have \(\dim_{\mathbb F} W_\Gamma\le1\). If \([\gamma]=0\), the quotient is zero and the zero boundary class represents \([\gamma]\). Otherwise there is a unique linear functional on \(W_\Gamma\) taking the value one at \([\gamma]\). Its pullback \(e\colon W\to \mathbb{F}\) is invariant. Were \(e\) to vanish on \(W\cap K_{\mathbb F}\), it would descend to \(jW\) and extend by zero on a monodromy-invariant complement in \(V_{\mathbb F}\). By semisimplicity such a complement exists, so this would define a nonzero invariant functional on \(V_{\mathbb F}\), contrary to \eqref{eq:compact-invariants}. There is therefore a boundary class \(k\in W\cap K_{\mathbb F}\) with \(e(k)=1\), so \([k]=[\gamma]\).

To make this representative invariant, we use the action on the punctures. Let \(\mathcal P_b=S_b\setminus L_b\), and let \(G_b\) be the image of \(\Gamma\) in the permutation group of the finite set \(\mathcal P_b\). The action on \(K_{\mathbb F}\) factors through \(G_b\), since the puncture classes generate \(K_{\mathbb F}\). The average
\[
       k_0=\frac{1}{|G_b|}\sum_{g\in G_b}gk
\]
is thus a finite sum even when the monodromy orbit of \(\gamma\) is infinite. Each summand lies in \(W\cap K_{\mathbb F}\) and has the same image as \(k\) in \(W_\Gamma\), since \(g\) acts on \(k\) by any of its lifts to \(\Gamma\). The average still represents \([\gamma]\), and every element of \(G_b\) fixes it by permuting the summands. Division by \(|G_b|\) is valid over either coefficient field. This proves that the natural map
\[
 (W\cap K_{\mathbb F})^\Gamma\longrightarrow W_\Gamma
\]
is surjective in all cases.

\subsection{Marked semistable models and local monodromy}\label{subsec:marked}

We transport the vanishing cycle of the chosen Morse point along a path from a regular value near its critical value \(h_0\) to the base value \(b\). This fixes the class \(\gamma\) in the reference fiber. To retain the boundary homology in the local calculation, we keep track of the punctures on the compact fibers over a punctured disk about \(h_0\).

After a finite base change we may work with the connected components of the generic fiber separately and regard the punctures as marked points. For each component, the marked semistable reduction theorem (\cite[Corollary~2.20]{Liu}) supplies, after a further finite base change if necessary, a model dominating the original compactification. Its central fiber is reduced and nodal, and the marked sections are disjoint and meet the smooth locus. In a local parameter the combined base change takes the form \(h=h_0+t^m\), with \(m\ge1\).

We explain why the chosen Morse neck can be retained. Near the Morse point the original equation \(uv=h-h_0\) becomes \(uv=t^m\). This surface is normal and its central fiber is already nodal. No marked section meets this neighborhood. The proper birational morphism from the dominating model is an isomorphism off finitely many points of the normal surface. Shrinking the neighborhood, we may thus glue the original base-changed chart back along the complement of its origin. The resulting model remains semistable and retains the specified node. More generally, a node with local equation \(uv=t^n\) has \emph{thickness} \(n\). Its resolution inserts a chain of \(n-1\) rational components, and the resulting \(n\) neck circles are isotopic in the nearby punctured fiber, as the node is disjoint from the marks.

For a node with equation \(uv=t^n\), the nearby fiber in the bidisk \(\{|u|,|v|<\rho\}\), where \(\rho>0\) is small, is the annulus
\[
 |t|^n/\rho<|u|<\rho,\qquad v=t^n/u.
\]
Its core circle \(|u|=|v|=|t|^{n/2}\) represents the vanishing cycle \(\varepsilon\). A positive turn of \(t\) leads to \(n\) Dehn twists about this circle relative to the boundary collars \cite[\S7.2, equations~(7.1)--(7.2)]{Benirschke}. Each twist adds a signed copy of the core to an arc crossing the neck once. The resulting Picard--Lefschetz action is
\[
 \alpha\longmapsto \alpha+\sigma n\langle \alpha,\varepsilon\rangle\varepsilon,
 \qquad \sigma\in\{1,-1\},
\]
where the common sign \(\sigma\) depends on the intersection convention. For a monodromy operator \(T\), the \emph{variation} of a class \(\alpha\) is \((T-\id)\alpha\), and the change in its period is \(I_{(T-\id)\alpha}\).

Outside the node neighborhoods the smooth proper family with boundary is trivial over the disk, with the marked sections fixed. Thus the positive local monodromy \(T\) of the base-changed family, a power of the original monodromy, is the product of the twists on the disjoint necks. For each neck \(e\), let \(n_e\) denote its thickness and \(\varepsilon_e\) the affine class of its oriented core. Note that their rational span \(D=\operatorname{span}_{\Q}\{\varepsilon_e\}_e\) contains \(\gamma\). On \(A\) we obtain
\[
 T=\id_{A}+N_A,\qquad
 N_A \alpha=\sigma\sum_e n_e\langle \alpha,\varepsilon_e\rangle\varepsilon_e,
 \qquad n_e>0,\qquad N_A^2=0.
\]
The neck circles have zero pairwise intersection, so a second application of the variation yields zero. For the corresponding relative homology formula, see \cite{Benirschke}. Write \(N_V\) for the variation induced on \(V\) and \(\delta_e=j\varepsilon_e\) for the compact node classes. For the corresponding calculation on compact fibers in a stable degeneration with smooth total space, see \cite{Hain}.

Over \(\R\) the compact intersection pairing expresses the variation as a sum of squares with a common sign,
\[
 \langle N_Vv,v\rangle=-\sigma\sum_e n_e\langle v,\delta_e\rangle^2.
\]
Since all the \(n_e\) are positive, we have \(\ker N_V=(jD)^\perp\) for the compact intersection pairing. Nondegeneracy and the inclusion \(\operatorname{im}N_V\subset jD\) then imply \(\operatorname{im}N_V=jD\). If \(jN_A \alpha=0\), applying the displayed identity to \(j\alpha\) shows that \(\langle j \alpha,\delta_e\rangle=0\) for every \(e\), hence \(N_A \alpha=0\). The restriction of \(j\) to \(\operatorname{im}N_A\) is therefore injective. It is surjective onto \(jD\) because \(jN_A=N_Vj\) and \(j\) is onto. All maps are well defined over \(\Q\), leading to the rational inverse
\[
 s_N=(j|_{\operatorname{im}N_A})^{-1}\colon jD\longrightarrow\operatorname{im}N_A .
\]
For \(d_0\in D\), the difference \(d_0-s_N(jd_0)\) belongs to \(D\cap K\). Thus \(D=\operatorname{im}N_A\oplus(D\cap K)\).

\subsection{The incidence matrix and the weighted graph}\label{sec:weighted-graph}

Among local variations the compact image \(j\gamma\) determines a unique lift \(s_N(j\gamma)\). To compute the difference \(\gamma-s_N(j\gamma)\) in affine homology, we must also know on which components the punctures lie. The missing information can be obtained by cutting the nearby compact fiber along its neck circles. Each piece corresponds to a component of the normalized central fiber. After the punctures are filled, the neck circles bounding a piece satisfy a homology relation. On the affine fiber the same relation also contains the puncture circles on that piece.

We use the marked dual graph to record this information.  In this graph, the vertices represent the pieces, the edges are the necks joining their two sides, and each puncture marks the vertex to which it specializes. Loops and parallel edges are allowed. The length \(n_e\) of an edge \(e\) is the thickness of its node,
 hence the number of twists contributed by that neck.

With vertex set \(\mathcal V\), edge set \(\mathcal E\) and an orientation on each edge, the graph has incidence map
\[
 \mathsf B\colon\mathbb Q^{\mathcal E}\longrightarrow\mathbb Q^{\mathcal V}.
\]
The column of an edge \(e\colon u\to v\) has entry \(-1\) at \(u\) and \(+1\) at \(v\), with zero column for a loop. Thus \(\ker \mathsf B\) consists of the edge assignments with balanced incoming and outgoing sums at every vertex. If \(q=(q_v)_{v\in\mathcal V}\) is a vector of vertex values, then \((\mathsf B^{\mathsf t}q)_e=q_v-q_u\), where \({\cdot}^{\mathsf t}\) denotes transpose. The diagonal length matrix \(\mathsf Q\) and the associated graph Laplacian \(\Delta\) are given by
\[
 \mathsf Q=\operatorname{diag}(n_e),\qquad
 \Delta=\mathsf B\mathsf Q^{-1}\mathsf B^{\mathsf t},\qquad
 q^{\mathsf t}\Delta q=\sum_{e:u\to v}\frac{(q_v-q_u)^2}{n_e}.
\]
Thus \(\Delta\) is the weighted graph Laplacian with edge conductances \(1/n_e\) (see \cite{deJongShokrieh}), and its kernel consists of the functions constant on each connected component. On the integral cycle lattice \(\ker\mathsf B\cap\mathbb Z^{\mathcal E}\), the matrix \(\mathsf Q\) provides the edge-length pairing (\cite{HolmesMolchoOrecchiaPoiret}).

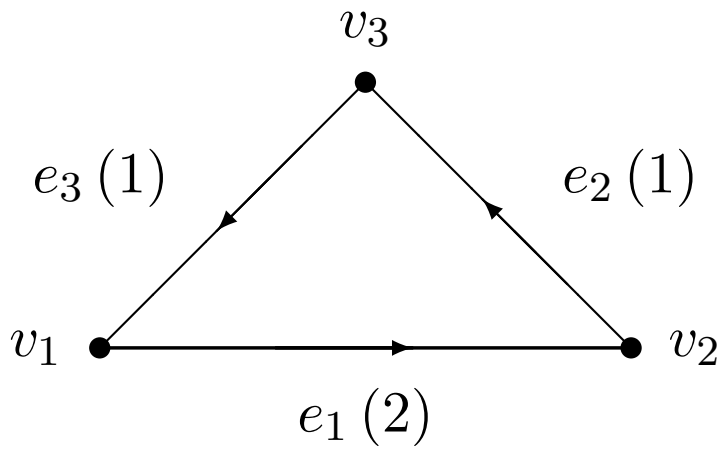
\begin{figure}[htb]
\centering
\(\displaystyle
\vcenter{\hbox{%
  \setlength{\unitlength}{1pt}%
  \begin{picture}(154,90)(0,-4)
    \linethickness{0.65pt}
    \put(27,16){\line(1,0){100}}
    \put(127,16){\line(-1,1){50}}
    \put(77,66){\line(-1,-1){50}}
    \put(60,16){\vector(1,0){26}}
    \put(115,28){\vector(-1,1){16}}
    \put(65,54){\vector(-1,-1){16}}
    \put(27,16){\circle*{4}}
    \put(127,16){\circle*{4}}
    \put(77,66){\circle*{4}}
    \put(20,16){\makebox(0,0)[r]{\(v_1\)}}
    \put(134,16){\makebox(0,0)[l]{\(v_2\)}}
    \put(77,76){\makebox(0,0){\(v_3\)}}
    \put(77,3){\makebox(0,0){\(e_1\,(2)\)}}
    \put(114,48){\makebox(0,0)[l]{\(e_2\,(1)\)}}
    \put(40,48){\makebox(0,0)[r]{\(e_3\,(1)\)}}
  \end{picture}}}
\qquad
\begin{gathered}
 \mathsf B=\begin{pmatrix}-1&0&1\\ 1&-1&0\\0&1&-1\end{pmatrix},
 \qquad \mathsf Q=\operatorname{diag}(2,1,1),\\[5pt]
 \Delta=\tfrac12\begin{pmatrix}3&-1&-2\\-1&3&-2\\-2&-2&4\end{pmatrix}.
\end{gathered}
\)
\caption{An oriented dual graph. The number in parentheses on each edge is
its node thickness. Rows of \(\mathsf B\) are indexed by \(v_1,v_2,v_3\)
and columns by \(e_1,e_2,e_3\). The edge \(e_1\colon v_1\to v_2\)
has incidence column \((-1,1,0)^{\mathsf t}\) and conductance \(1/2\).}
\label{fig:weighted-triangle}
\end{figure}

Figure~\ref{fig:weighted-triangle} shows the matrices for the marked graph of the pencil in Section~\ref{subsec:elliptic-example}. For instance, the ends of \(e_2\) determine the column \((0,-1,1)^{\mathsf t}\). Reversing an edge changes the sign of its incidence column. The two sign changes in \(\mathsf B\mathsf Q^{-1}\mathsf B^{\mathsf t}\) cancel, so \(\Delta\) is independent of these orientations.

We assign to  each neck circle the boundary orientation on the source side of its edge. With this convention \(\eta\colon\Q^{\mathcal E}\to D\) sends each edge basis vector to the class of the corresponding oriented circle. For a vertex \(v\), let \(e_v\) be its coordinate vector and \(C_v\) the sum of the classes \(c_q\) of the punctures on its piece. Removing small disks about these punctures leaves a surface with boundary. Its two types of boundary contribute \(-\eta(\mathsf B^{\mathsf t}e_v)\) at the necks and \(-C_v\) at the punctures. Hence
\[
 \eta(\mathsf B^{\mathsf t}e_v)+C_v=0,\qquad
        \sum_v C_v=0,
\]
where the sum in the second relation is over the vertices of a connected component. Filling the punctures sends every \(C_v\) to zero. The calculation in Section~\ref{subsec:proof-local} shows that the resulting vertex relations generate all relations among the compact node classes.

\subsection{Newton polygons and the moving terms of a Puiseux branch}\label{sec:newton-puiseux}

To determine which punctures can contribute to a time period, we compare the order of the time differential with the first term of a branch that varies with the energy. Suppose the corresponding direction at infinity has multiplicity \(r\) in the leading homogeneous part \(H_d\). After a linear change of coordinates of determinant one, chosen real if the direction is real, we may place this direction at \([0:1:0]\). In the chart \(X=x/y,\ Z=1/y\), the equation of a level becomes
\[
 f_h(X,Z)=f_0(X,Z)-hZ^d=0,\qquad f_0(X,Z)=Z^dH(X/Z,1/Z).
\]
In this chart the multiplicity assumption means that
\[
 f_0(X,0)=cX^r+O(X^{r+1}),\qquad c\ne0.
\]
At a generic energy \(h\), the Newton--Puiseux theorem parametrizes each branch by a primitive convergent series (see, e.g., \cite{Fischer}). In the coordinates above it takes the form
\[
 Z=s^p,\qquad X=X(s,h)=\sum_{j\geq1}a_j(h)s^j .
\]
The integer \(p\) is the least common denominator of the exponents in \(Z\), or equivalently the intersection multiplicity of the branch with \(Z=0\). For fixed \(Z\ne0\), the \(p\) changes \(s\mapsto\zeta s\) with \(\zeta^p=1\) parametrize distinct roots representing the same puncture. Thus the sum of the multiplicities \(p\) over the punctures in this direction is \(r\). On a sufficiently small disk of generic energies the discriminant of the local Weierstrass polynomial in \(X\) is a power of \(Z\) times a unit. Off \(Z=0\) the roots form an unramified cover of the product of a punctured disk with the simply connected energy disk. Note that a common power substitution in \(Z\) kills the monodromy. The resulting holomorphic roots are bounded and extend across \(s=0\), so each coefficient \(a_j(h)\) is holomorphic on the energy disk.

The identity \(f_0(X(s,h),s^p)=hs^{dp}\) ensures that some coefficient varies with \(h\). Write \(n\) for the first index for which \(a_n\) varies with \(h\)
and \(\rho(s)=\sum_{j<n}a_js^j\). Each nonzero term \(s^iY^j\) in \(f_0(\rho(s)+Y,s^p)\) determines the exponent pair \((j,i)\). The lower boundary of the convex hull of the upper-right quadrants based at these points is the \emph{Newton polygon}. Substituting \(Y=s^nu\) collects the terms of least weight \(i+nj\) on a supporting line of slope \(-n\). The energy term $hZ^d$ has exponent pair \((0,dp)\).

To see why the least weight equals \(dp\), denote it by \(w\). The coefficient of \(s^w\) after the substitution is a nonzero polynomial in \(u\) with constant coefficients. Indeed, a given power \(u^j\) on the supporting line comes from a single pair \((j,w-nj)\), and the coefficients of \(\rho\) are independent of \(h\). Along the branch, \(u=a_n(h)+O(s)\). If \(w<dp\), comparison with \(hs^{dp}\) forces \(a_n(h)\) to take values in the finite root set of this fixed polynomial. Holomorphicity on the energy disk would then make \(a_n\) constant, contrary to the definition of \(n\). If \(w>dp\), the coefficient at order \(dp\) on the left is zero, whereas on the right it equals \(h\) in $f_0(X,Z)=hZ^d$. We call the coefficient of \(s^{dp}\) in \(f_0(\rho+s^nu,s^p)\) the \emph{first moving Newton polynomial} and denote it by \(\Psi\). Its coefficients are fixed. The term \emph{moving} refers to its root \(a_n(h)\) in the equation \(\Psi(a_n(h))=h\). In particular, \(\Psi\) is nonconstant and
\begin{equation}\label{eq:newton-first}
 E(s,u;h):=s^{-dp}f_h\bigl(\rho(s)+s^nu,s^p\bigr)
     =\Psi(u)-h+\sum_{k\geq1}s^kE_k(u),\qquad \Psi,E_k\in\mathbb C[u].
\end{equation}
The coefficient of \(u^r\) in \(f_0(\rho(s)+s^nu,s^p)\) has order exactly \(rn\), since \(\partial_X^r f_0(0,0)/r!=c\). Consequently
\begin{equation}\label{eq:newton-inequality}
 dp\leq rn.
\end{equation}

Differentiating \(f_h(X(s,h),s^p)=0\) at fixed \(s\), we have \(f_{h,X}\partial_hX=Z^d\), where \(f_{h,X}=\partial f_h/\partial X\). Since \(H_x=Z^{1-d}f_{h,X}\) and \(\mathrm{d}y=-p\,s^{-p-1}\mathrm{d}s\), the first identity below follows from substitution in \(\mathrm{d}y/H_x\), while the second follows from \(\partial_hX=s^n(a_n'(h)+O(s))\) at a generic energy.
\begin{equation}\label{eq:time-form-puiseux}
 \omega_h=-p\,s^{-2p-1}\partial_hX(s,h)\,\mathrm{d}s,\qquad
 \operatorname{ord}_s\omega_h=n-2p-1 .
\end{equation}
Here \(\operatorname{ord}_s\omega_h\) denotes the order of the coefficient of \(\mathrm{d}s\). A pole requires \(n\le2p\), whence \(r\ge d/2\) by \eqref{eq:newton-inequality} (see also \cite[\S4, proof of Theorem~1.2]{DongLiuYang}).

Taking the coefficient of \(s^{-1}\mathrm{d}s\) in \eqref{eq:time-form-puiseux} we get the residue at the puncture \(q\),
\begin{equation}\label{eq:residue-coefficient}
 \operatorname{Res}_q\omega_h=-p\,\frac{\mathrm{d} b_2(q,h)}{\mathrm{d}h},
 \qquad b_2(q,h)=[s^{2p}]X(s,h),
\end{equation}
where \([s^j]\) extracts the coefficient of \(s^j\). The formula also holds at a higher-order pole. The change of phase \(s\mapsto\zeta s\), with \(\zeta^p=1\), multiplies the coefficient of \(s^j\) by \(\zeta^j\). For \(j=2p\) this multiplier is one. Thus all \(p\) series representing the puncture \(q\) have the same coefficient \(b_2(q,h)\). We may remove finitely many additional energies so that the orders of the local coordinate \(Z\) along the puncture sections are constant. Indeed, along each horizontal component of the resolved pencil the order is the multiplicity of the component in the divisor of \(Z\), away from its intersections with other components of this divisor and the branch points of the projection. Hence \(p\) is constant along a puncture orbit. Its residue sum is \(-p\) times the derivative of the sum of the coefficients \(b_2(q,h)\), counted once per puncture.

Away from the critical values of \(\Psi\), write \(\xi_1(h),\ldots,\xi_\ell(h)\) for the local solutions of \(\Psi(u)=h\), where \(\ell=\deg \Psi\). The implicit function theorem guarantees a unique holomorphic solution \(u_i(s,h)\) of \(E(s,u;h)=0\) with \(u_i(0,h)=\xi_i(h)\). Conversely, if a Puiseux root agrees with \(\rho\) at every exponent below \(n\), including fractional exponents on a common cover, then \((X-\rho)/s^n\) has a finite limit, necessarily a root of \(\Psi(u)=h\). Uniqueness identifies it with the corresponding \(u_i\). Thus exactly \(\ell\) roots have this prescribed initial expansion.

We verify that all these series have the same primitive parameter. Exclude the critical values of \(\Psi\) and the value \(\Psi(0)\). Then
\[
 \gcd\bigl(\{p,n\}\cup\{j<n:a_j\ne0\}\bigr)=1.
\]
Otherwise a nontrivial \(p\)-th root of unity would fix both \(\rho(s)\) and \(s^n\). By uniqueness of the implicit solution it would fix the entire selected series, contrary to primitivity. Since each \(\xi_i(h)\) is nonzero, the same gcd condition implies primitivity for all \(\ell\) series.

Over this smaller base, the cover \(\Psi(u)=h\) is connected because its total space is the \(u\)-plane minus finitely many points. Its monodromy permutes the \(\xi_i\) transitively and, by uniqueness, permutes their series in the same way. Sending a series to its puncture is equivariant. Its image is therefore one puncture orbit, with the same number of series over each puncture. This is also a complete orbit over \(B\), since every loop in \(B\) can be deformed to avoid the additional deleted values.

For \(n=2p\) it is convenient to measure all contact orders in one parameter. If \(m_0\) is a common multiple of the ramification indices of the \(r\) roots, write \(Z=t^{m_0}\) and, on the selected phase, \(s=t^{m_0/p}\). The term \(s^{2p}\) then has order \(2m_0\) in \(t\). A root agreeing with the selected one at every order below \(2m_0\) would have \((X-\rho)/s^{2p}\) bounded and would therefore be among the \(\ell\) roots just counted. If \(\ell=1\), this condition already determines the selected root, so every other root differs from it before order \(2m_0\).

When the first moving term is \(b_2(q,h)Z^2\), each of the \(\ell\) series has the form \(X_i=\rho+s^{2p}(\xi_i(h)+O(s))\). Thus \(\xi_i(h)\) is precisely the coefficient occurring in the residue formula. If \(\ell\ge2\), the coefficient of \(u^{\ell-1}\) in \(\Psi(u)-h\) is independent of \(h\), and Vi\`ete's formula reads
\[
 \sum_{i=1}^{\ell}\xi_i(h)=-\frac{[u^{\ell-1}]\Psi}{[u^\ell]\Psi}.
\]
Each puncture occurs equally often in this sum and all its phases have the same coefficient. After division by that multiplicity, the sum is still constant and contains each \(b_2(q,h)\) in the puncture orbit exactly once. Its derivative vanishes, so the complete residue sum vanishes by \eqref{eq:residue-coefficient}. If \(\ell=1\), write \(\Psi(u)=c_1u+c_0\). Then \(\Psi(u)=h\) implies \(b_2(q,h)=(h-c_0)/c_1\), so the residue is the constant \(-p/c_1\).

\section{Proofs of the main results}\label{sec:proofs}

\subsection{Global boundary representation}\label{subsec:proof-global}

\begin{proof}[Proof of Theorem~\ref{thm:boundary}]
The same argument applies to the time differential and to the restriction of a polynomial one-form. For either choice \(\vartheta_h\), we write \(I^{\vartheta}_\alpha(h)=\int_{\alpha_h}\vartheta_h\), with \(I_\alpha\) reserved for the time differential.

\smallskip
\noindent\emph{The boundary representative.} If \(I^{\vartheta}_\gamma\) is single-valued on \(B\), then \(I^{\vartheta}_{M\gamma}=I^{\vartheta}_\gamma\) as germs for every \(M\in\Gamma\). By linearity the period map on \(W=\mathbb{F}[\Gamma]\gamma\) factors through \(W_\Gamma\). The surjection of Section~\ref{sec:affine-compact} supplies a class \(k_0\in(W\cap K_{\mathbb F})^\Gamma\) with the same image as \(\gamma\) in \(W_\Gamma\). Hence \(I^{\vartheta}_{k_0}=I^{\vartheta}_\gamma\).

A boundary class can have several expressions in puncture circles, since on each compact component their sum is zero. Thus the invariance of \(k_0\) need not be apparent in the coefficients of a chosen expression for it. To obtain coefficients constant on each complete orbit, we average a lift before imposing these relations. On the free vector space \(\mathbb{F}^{\mathcal P_b}\) with basis \((e_q)_{q\in\mathcal P_b}\), the map \(\pi(e_q)=c_q\) onto \(K_{\mathbb F}\) commutes with the action of \(G_b\). For any lift \(u=\sum_q b_qe_q\) of \(k_0\), the average
\[
 \bar u=\frac{1}{|G_b|}\sum_{g\in G_b}gu
       =\sum_{\mathcal O}a_{\mathcal O}\sum_{q\in\mathcal O}e_q,
 \qquad
 a_{\mathcal O}=\frac{1}{|\mathcal O|}\sum_{q\in\mathcal O} b_q
\]
still maps to \(k_0\), since every \(gk_0\) equals \(k_0\). Indeed, for fixed \(p,q\) in the same orbit, exactly \(|G_b|/|\mathcal O|\) permutations in \(G_b\) send \(p\) to \(q\). The common coefficient is therefore the arithmetic mean of the original \(b_p\) over that orbit. Integrating the corresponding puncture circles now provides the sum of the residues on each complete orbit,
\begin{equation}\label{eq:boundary-trace}
 I^{\vartheta}_\gamma(h)=2\pi\mathrm{i}\sum_{\mathcal O} a_{\mathcal O}
                  \sum_{q\in\mathcal O_h}\operatorname{Res}_q\vartheta_h,
 \qquad a_{\mathcal O}\in \mathbb{F}.
\end{equation}
Here \(\mathcal O_h\) is the continuation of \(\mathcal O\) from \(b\) to \(h\). The coefficients \(a_{\mathcal O}\) are independent of \(h\) and can be chosen rational for \(\gamma\in A\).

\smallskip
\noindent\emph{Polynomiality.}
The individual Puiseux coefficients over a puncture orbit may be multivalued in \(h\). A contour around all the bounded roots of its Newton equation computes their sum with the same multiplicity at each puncture. At a puncture in the orbit, the Newton expansion \eqref{eq:newton-first} has \(\ell=\deg \Psi\) bounded roots \(u_1(s,h),\ldots,u_\ell(s,h)\). We claim that every coefficient in \(s\) of
\[
 \sum_{\nu=1}^{\ell}\bigl(\rho(s)+s^n u_\nu(s,h)\bigr)^a
\]
is polynomial in \(h\), for every integer \(a\ge0\).

On a sufficiently small disk of generic energies, one positively oriented circle \(\mathcal C\) in the \(u\)-plane encloses all the roots of \(\Psi(u)=h\) for every \(h\) in the disk. For small \(s\), Rouch\'e's theorem shows that \(\mathcal C\) encloses precisely the \(\ell\) bounded roots of \(E\). The argument principle expresses the sum as
\[
 \frac{1}{2\pi\mathrm{i}}\int_{\mathcal C}
     \bigl(\rho(s)+s^n u\bigr)^a\frac{\partial_u E(s,u;h)}{E(s,u;h)}\,\mathrm{d}u .
\]
The expansion in \(s\) is uniform on \(\mathcal C\), and each coefficient of the integrand is a finite sum of terms \(P(u,h)/(\Psi(u)-h)^j\) with \(P\in\C[u,h]\) and \(j\ge0\). All finite poles lie inside \(\mathcal C\), so the normalized integral is the coefficient of \(u^{-1}\) in the Laurent expansion at infinity. Expansion of the denominators divides only by powers of the constant leading coefficient of \(\Psi\). The resulting coefficient is therefore polynomial in \(h\).

Modulo an exact polynomial form, every polynomial one-form is a linear combination of monomials \(x^a y^j\,\mathrm{d}y\), \(a,j\ge0\). Indeed, the coefficient of \(\mathrm{d}x\) can be integrated polynomially with respect to \(x\). The residue of such a monomial is
\[
 -p[s^{p(a+j+1)}]X^a.
\]
As shown in Section~\ref{sec:newton-puiseux},
summing over the \(u_\nu\) counts each puncture in the orbit with the same multiplicity. Polynomiality of the orbit sum then follows upon dividing by this multiplicity. As for the time differential, equation \eqref{eq:time-form-puiseux} identifies \(\omega_h\) with the \(h\)-derivative of \(x\,\mathrm{d}y\) at fixed \(s\). Taking residues commutes with this derivative. Consequently, equation~\eqref{eq:boundary-trace} implies polynomiality of \(I^{\vartheta}_\gamma\), also for a disconnected generic fiber.

\smallskip
\noindent\emph{Real periods.} For a real isochronous center we work over \(\Q\). Take \(B\) stable under conjugation, and choose a nearby real base value \(b\). Complex conjugation \(\iota\) fixes the oriented real oval pointwise, whereas it reverses the orientation of a positive circle about a puncture. Thus \(\iota c_q=-c_{\bar q}\). Since \(\iota\) conjugates a monodromy path to its complex conjugate, it preserves \(W\) and normalizes the puncture permutation group. In particular, \((k_0+\iota k_0)/2\) is again monodromy invariant. Both classes in this average have period \(C=I_\gamma\) on the real interval, because their periods are complex conjugates and \(C\) is real.

On the free puncture space the corresponding involution is \(e_q\mapsto-e_{\bar q}\). Applying the same two-term average to \(\bar u\) replaces the coefficient on \(\mathcal O\) by \((a_{\mathcal O}-a_{\overline{\mathcal O}})/2\). The resulting coefficient vanishes on a self-conjugate orbit and changes sign between the two members of a conjugate pair. We denote the resulting coefficients again by \(a_{\mathcal O}\). On the real interval the residue sums on the two orbits are complex conjugates, so their contributions to \eqref{eq:boundary-trace} combine to yield
\begin{equation}\label{eq:real-traces}
 C=-4\pi \sum_{\{\mathcal O,\overline{\mathcal O}\},\
                   \mathcal O\ne\overline{\mathcal O}}
       a_{\mathcal O}\operatorname{Im}
         \sum_{q\in\mathcal O_h}\operatorname{Res}_q\omega_h,
 \qquad a_{\mathcal O}\in\Q,
\end{equation}
where one representative is chosen from each pair. Since \(C\ne0\), at least one pair of distinct conjugate orbits has nonreal residue sums.
\end{proof}

\subsection{The local boundary representative}\label{subsec:proof-local}

\begin{proof}[Proof of Theorem~\ref{thm:local-main}]
For a specified Morse cycle \(\gamma\), the class \(s_N(j\gamma)\) constructed in Section~\ref{subsec:marked} already has the required compact image. To use isochronicity we need to show that the lift is the variation of a class in the rational orbit span \(W=\Q[\Gamma]\gamma\), where the period is unchanged by continuation. We first establish this fact and then compute the resulting boundary class.

\smallskip
\noindent\emph{The lift in the orbit span.} By semisimplicity, \(jW\) has a \(\Gamma\)-invariant complement in \(V\). Since \(N_V\) preserves both summands, we have
\[
 \operatorname{im}N_V\cap jW=N_V(jW).
\]
As \(j\gamma\in jD=\operatorname{im}N_V\), we may choose \(w\in W\) with \(N_V(jw)=j\gamma\). Then \(N_Aw\) maps to \(j\gamma\), and \(s_N(j\gamma)=N_Aw\). It follows that
\[
 \kappa_\gamma=\gamma-s_N(j\gamma)\in W\cap D\cap K,
 \qquad s_N(j\gamma)\in N_AW.
\]
If the center period is constant, i.e., \(I_\gamma=C\), every translate of \(\gamma\) has the same period germ. By linearity \(I_{Tw-w}=0\) for every \(w\in W\), and in particular the variation subtracted from \(\gamma\) has zero period. Thus
\begin{equation}\label{eq:local-period}
 \int_{(\kappa_\gamma)_h}\omega_h=C.
\end{equation}
Since \(N_A^2=0\), we have \(T^m-\id=mN_A\) for every integer \(m\ge1\). Consequently, the image of the variation remains unchanged, as do the lift \(s_N(j\gamma)\) and the class \(\kappa_\gamma\).

\smallskip
\noindent\emph{The graph formula.} To identify the punctures that occur in \(\kappa_\gamma\), we describe two subspaces in the edge coordinates of the marked dual graph. The boundary of a cut piece disappears on compactification, whereas crossing a neck contributes to local variation with a coefficient equal to its thickness. These two operations determine the cut space and the weighted cycle space, respectively.

Let \(S\) be the nearby compact fiber and \(\mathcal N\) the union of its neck circles. The boundaries of the cut pieces generate the relations among the neck classes in \(\mathcal{H}_1(S,\Q)\). Indeed, in a triangulation of \(S\) for which \(\mathcal N\) is a subcomplex, a bounding two-chain has a simple description. If its boundary lies on \(\mathcal N\), two adjacent triangles oriented by \(S\) have equal coefficients across an edge outside \(\mathcal N\). The coefficient is therefore constant on each cut piece. Conversely, each oriented piece is itself a bounding two-chain. In the notation of Section~\ref{sec:weighted-graph}, this says
\[
 \ker(j\circ\eta)=\operatorname{im}\mathsf B^{\mathsf t},
 \qquad
 jD\simeq\Q^{\mathcal E}/\operatorname{im}\mathsf B^{\mathsf t}.
\]

The intersection vector \((\langle v,j\varepsilon_e\rangle)_{e\in\mathcal E}\) of a class \(v\in V\) annihilates the relations and hence lies in \(\ker\mathsf B\). Conversely, each vector in \(\ker\mathsf B\) determines a functional on \(jD\). Any extension of this functional to \(V\) is represented by a class \(v\) under the nondegenerate compact intersection pairing. Since \(j\) is onto, the multitwist formula takes the form
\[
 \operatorname{im}N_A=\eta(\mathsf Q\ker\mathsf B).
\]

With the distinguished edge \(e_0\) oriented so that its neck represents \(\gamma\), its coordinate vector \(a\in\Q^{\mathcal E}\) satisfies \(\eta(a)=\gamma\). We seek a vector representing the same compact class as \(a\) whose affine class is a local variation. The first requirement allows us to subtract a cut vector \(\mathsf B^{\mathsf t}q\). To meet the second, we choose \(q\) so that the remainder belongs to \(\mathsf Q\ker\mathsf B\). Equivalently, \(\mathsf Q^{-1}(a-\mathsf B^{\mathsf t}q)\) must have zero incidence at each vertex. This is precisely the equation
\begin{equation}\label{eq:graph-laplacian}
 \Delta q=\mathsf B\mathsf Q^{-1}a.
\end{equation}
The right-hand side sums to zero on each connected component and hence belongs to the image of \(\Delta\). There is a rational solution \(q\), unique up to a constant on each component. Now \(\eta(a-\mathsf B^{\mathsf t}q)\) lies in \(\operatorname{im}N_A\) and maps to \(j\gamma\), which identifies the lift. The vertex boundary relations now read
\begin{equation}\label{eq:graph-boundary}
 s_N(j\gamma)=\eta(a-\mathsf B^{\mathsf t}q),
 \qquad
 \kappa_\gamma=\eta(\mathsf B^{\mathsf t}q)=-\sum_{v\in\mathcal V}q_v C_v,
\end{equation}
where the second identity is taken in affine homology. Adding a constant to \(q\) on one component has no effect, since the sum of the \(C_v\) on that component vanishes.

For a bridge, the neck circle separates the compact component. Thus \(j\gamma=0\) and \(\kappa_\gamma=\gamma\), which is, up to sign, the sum of the puncture classes on one side of the cut. For a loop, the incidence column is zero, so equation \eqref{eq:graph-laplacian} admits \(q=0\) and \(\kappa_\gamma=0\).

\smallskip
\noindent\emph{The node periods.} Let \(\beta=a-\mathsf B^{\mathsf t}q\) and \(I_e=I_{\varepsilon_e}\). For the inner product with matrix \(\mathsf Q^{-1}\), equation~\eqref{eq:graph-laplacian} identifies \(\beta\) as the orthogonal projection of \(a\) onto \(\mathsf Q\ker\mathsf B\). This implies
\begin{equation}\label{eq:node-period-relation}
 \beta_{e_0}=n_{e_0}\beta^{\mathsf t}\mathsf Q^{-1}\beta,
 \qquad
 \sum_{e\in\mathcal E}\beta_e I_e(h)=0
 \quad\text{if the center is isochronous}.
\end{equation}
The first identity follows by pairing \(a=\beta+\mathsf B^{\mathsf t}q\) with \(\beta\) in this inner product. For a non-loop edge \(e_0\) with endpoints \(u,v\), equation~\eqref{eq:graph-laplacian} identifies \(\beta_{e_0}\) with the Foster coefficient \(1-R_{\mathrm{eff}}(u,v)/n_{e_0}\) in its connected component, where the edge resistances are the lengths \(n_e\) (\cite{deJongShokrieh}). Indeed, \(n_{e_0}q\) is a potential for a unit current between the endpoints. Loops have zero incidence column and do not affect effective resistance. For a loop the same formula yields \(\beta_{e_0}=1\), since \(R_{\mathrm{eff}}(u,u)=0\). The first identity shows that \(\beta_{e_0}>0\) precisely when the projection of \(a\) is nonzero. This occurs exactly when some vector of \(\ker\mathsf B\) has nonzero \(e_0\)-coordinate, or equivalently when \(e_0\) belongs to a graph cycle. The period identity follows from \(\eta(\beta)=s_N(j\gamma)\in N_AW\). For a related monodromy relation among node periods, see \cite{Benirschke}.

Oriented simple graph cycles span \(\ker\mathsf B\). Consequently \(\mathsf Q\ker\mathsf B\) is an orthogonal sum of subspaces supported on the graph blocks, and \(\beta\) is supported on the block of \(e_0\). If \(j\gamma\ne0\), then \(e_0\) is not a bridge, so \(\beta_{e_0}>0\).  We can therefore solve \eqref{eq:node-period-relation} for \(I_{e_0}\) in terms of the other periods in its block. Conversely, if \(j\gamma=0\), the simple neck circle separates its compact component, so its edge is a bridge. Its block contains no other node, whereas the center period is nonzero.
\end{proof}

\begin{proof}[Proof of Theorem~\ref{thm:orbit-intersections}]
Write \(v=j\gamma\). Filling the punctures preserves algebraic intersection, so
\(\langle\gamma,M\gamma\rangle=\langle v,Mv\rangle\) for every \(M\in\Gamma\).
Let \(T\in\Gamma\) be the positive local loop after the base change at the critical value, transported to the base point along the chosen path. Write \(N=T-\id\) on \(V\). The compact neck classes \(\delta_e\) of Section~\ref{subsec:marked} include \(\delta_{e_0}=v\), with a suitable orientation, and
\begin{equation}\label{eq:orbit-positive}
   N^2=0,\qquad
   |\langle z,Nz\rangle|=\sum_e n_e\langle z,\delta_e\rangle^2,
   \qquad
   \im N=\operatorname{span}_{\Q}\{\delta_e\}.
\end{equation}
Since every \(n_e>0\), vanishing of this sum is equivalent to \(Nz=0\) by the multitwist formula.

\smallskip
\noindent\emph{\textup{(i)} implies \textup{(ii)}, and \textup{(ii)} implies \textup{(iii)}.}
If \(v=0\), then \(\gamma\in K\). The puncture circles generate \(K\), and monodromy permutes these circles, so the action on \(K\) factors through a finite group. Thus the affine orbit is finite. Its image under the equivariant map \(j\) is the entire compact orbit, which proves the second implication.

\smallskip
\noindent\emph{\textup{(iii)} implies \textup{(iv)}.}
Suppose the compact orbit is finite and fix \(M\in\Gamma\). Some positive power \(T^m\) fixes \(w=Mv\), because \(T\) permutes that finite orbit. Since \(T^m=\id+mN\), we have \(Nw=0\). Every summand in \eqref{eq:orbit-positive} therefore vanishes, including the one at the chosen neck. Thus \(\langle Mv,v\rangle=0\), as required.

\smallskip
\noindent\emph{\textup{(iv)} implies \textup{(i)}.}
Let \(U=\Q[\Gamma]v\). Under \textup{(iv)}, \(v\) is orthogonal to every translate of itself and hence to \(U\). On the other hand, \(v\in\im N\) by \eqref{eq:orbit-positive}. By compact semisimplicity (Section~\ref{sec:affine-compact}), \(U\) admits a \(\Gamma\)-invariant complement in \(V\). Projection onto \(U\) along this complement commutes with \(T\) and hence with \(N\). Projecting any preimage of \(v\) under \(N\), we obtain \(x\in U\) such that \(Nx=v\). Orthogonality now implies \(\langle x,Nx\rangle=\langle x,v\rangle=0\). By \eqref{eq:orbit-positive}, \(Nx=0\), so \(v=0\). This closes the chain of implications. In particular, under \textup{(iv)} the compact orbit is \(\{0\}\) and the affine orbit is finite by the first step.

It remains to prove the growth assertion. If \(v\ne0\), the implication just proved ensures that some \(w=Mv\) satisfies \(\langle w,v\rangle\ne0\). In \eqref{eq:orbit-positive} the term indexed by \(e_0\) is then strictly positive. Thus \(c=|\langle w,Nw\rangle|\) is a positive integer, since the neck classes and \(w\) are integral. Set \(G=M^{-1}TM\). Monodromy preserves intersection and \(T^k=\id+kN\), whence
\[
 |\langle\gamma,G^k\gamma\rangle|
 =|\langle w,T^kw\rangle|=k c \qquad(k\ge1).
\]
At an isochronous point the constant germ \(I_\gamma\) continues to itself along every loop. Consequently \(I_{G^k\gamma-\gamma}=0\), while the intersection of \(G^k\gamma-\gamma\) with \(\gamma\) has absolute value \(kc\).
\end{proof}

With a finite symmetric generating set for monodromy, one can test condition \({\rm(iv)}\) using only finitely many intersections. If \(r=\dim_{\Q}V>0\), it suffices to use words of length at most \(r-1\). Indeed, the spans of the translates of \(v\) of length at most \(i\) increase strictly until they are invariant under every generator. For \(v\ne0\) the initial span has dimension one, so the span at \(i=r-1\) is already \(U\). For \(r=0\) all compact classes vanish.

\subsection{Finite branching and local monodromy}\label{sec:local-consequences}

For a Morse vanishing cycle, the canonical class of Theorem~\ref{thm:local-main} can represent the period even when the period has several branches.

\begin{corollary}[Finitely many branches of a period]\label{thm:finite-branches}
If analytic continuation of the time period \(I_\gamma\) of a Morse vanishing cycle produces only finitely many distinct germs at \(b\), then \(I_\gamma=I_{\kappa_\gamma}\) as germs. If all locally labeled puncture residues are constant, every nonconstant time period of such a cycle has infinitely many branches.
\end{corollary}

\begin{proof}
Let $T=\id+N_A$ be the monodromy of the marked semistable model. Continuation
by $T$ permutes the finitely many germs $I_{g\gamma}$, $g\in\Gamma$, so some
positive power $T^a$ fixes all of them. Since the classes $g\gamma$ span
$W$, integration annihilates $(T^a-\id)W=aN_AW$. Theorem~\ref{thm:local-main}
shows $\gamma-\kappa_\gamma\in N_AW$, hence $I_\gamma=I_{\kappa_\gamma}$.
The latter period is a fixed linear combination of puncture residues,
and is therefore locally constant when those residues are locally constant.
\end{proof}

The simplest case in which the graph alone determines the boundary representative is that of a loop at a single vertex.

\begin{corollary}[A loop in the marked dual graph]\label{cor:self-loop}
If the edge of the chosen Morse point is a loop in the marked dual graph,
then $\kappa_\gamma=0$ and $I_\gamma$ cannot be a nonzero constant.
\end{corollary}

\begin{proof}
The column of the incidence matrix corresponding to a loop is zero.
Thus the right-hand side of the Laplacian equation~\eqref{eq:graph-laplacian}
vanishes, and taking the vertex potential to be zero in
\eqref{eq:graph-boundary} implies $\kappa_\gamma=0$.
The period assertion follows from Theorem~\ref{thm:local-main}.
\end{proof}

\begin{proof}[Proof of Theorem \ref{thm:transvection}]
The constant period first forces the transvection to act trivially on the compact orbit span, by the argument of Gavrilov (\cite[proof of Theorem~4.1]{Gavrilov}). To reach the whole of compact homology we then use semisimplicity.
Let $T_0$ denote the affine local monodromy before base change. A nonzero
constant period, normalized by its value on $\gamma$, defines a
monodromy-invariant rational functional $e$ on $W$. Indeed, it takes
the value $1$ on every translate of $\gamma$.
If $T_0^a-\id=c\langle\,\cdot\,,\gamma\rangle\gamma$, then
$e((T_0^a-\id)w)=0$ yields $\langle w,\gamma\rangle=0$ for every $w\in W$.
The induced compact transvection therefore acts trivially on $jW$.
By semisimplicity, $jW$ admits a $\Gamma$-invariant complement $V'$ in $V$. The variation of a class in $V'$ belongs to $V'\cap\Q j\gamma=0$.
The compact transvection is thus the identity, and nondegeneracy of the
intersection pairing on $V$ implies $j\gamma=0$.
\end{proof}

Under the assumption on regularity at infinity, the local geometric monodromy can be
supported in the Milnor neighborhoods of the finite singularities. Indeed, the product at infinity transports a circle in each cylindrical end over $U$, and thereby cuts off the ends of the fibers. After small Milnor neighborhoods of the critical points on $L_{h_0}$ have been removed, the remaining family is a submersion, including on its boundary, and
trivializes over a smaller disk by lifting radial paths using vector
fields tangent to the boundary. A projective level transverse to the
line at infinity is one setting in which the required product of the
ends holds.

\begin{proof}[Proof of Corollary \ref{cor:unibranch}]
We isolate the Morse transvection by showing that a common power of local monodromy acts trivially on the contributions of the additional singularities. The Milnor surface \(F_q\) of an analytically unibranch plane curve
singularity $q$ has one boundary component, so the intersection pairing
on $\mathcal{H}_1(F_q,\Q)$ is nondegenerate. The inclusion preserves this pairing and is therefore injective on $\mathcal{H}_1$. In particular, identifying
$\mathcal{H}_1(F_q,\Q)$ with its image, we may write
\[
 A=\mathcal{H}_1(F_q,\Q)\oplus \mathcal{H}_1(F_q,\Q)^\perp,
\]
where the orthogonal complement is taken for affine intersection.
The local monodromy supported on $F_q$ preserves the second summand and has variation
in the first, so it acts trivially on the second. On the first summand the action is the Milnor monodromy on \(\mathcal{H}_1(F_q,\Q)\). For an analytically irreducible plane curve germ, L\^e's theorem \cite[\S3.3, Theorem~(3.3.1), pp.~304--305]{LeDungTrang} shows that its minimal polynomial has distinct roots, all roots of unity. It therefore divides \(z^{m_q}-1\) for some positive integer \(m_q\), and the \(m_q\)-th power acts as the identity on this summand as well. The local monodromy is the product
of these commuting finite-order homological actions and the twist at the
Morse point, since all supports are disjoint. Raising it to a common
multiple of the finite orders yields the transvection of
Theorem~\ref{thm:transvection}.
\end{proof}

\subsection{The critical level of a real isochronous center}\label{subsec:proof-same-component}

\begin{proof}[Proof of Theorem~\ref{thm:same-component}]
If the two branches lie on the same irreducible component of the critical level, it suffices to construct a cycle whose variation is a nonzero multiple of \(\gamma\). The normalization of that component contains an embedded arc joining the two preimages of the Morse point, with interior disjoint from all preimages of singularities and points at infinity.
The interior may also be chosen to avoid the finitely many centers of the modifications in Section~\ref{subsec:marked}. Since the component has multiplicity one, the compact arc obtained by truncating it at the Morse neighborhood lies in the smooth locus of the family. Its transport to a nearby fiber closes across the center annulus to give a curve of class \(\alpha\). This curve crosses the chosen neck once and avoids all other necks. If the neck is subdivided, it crosses each of the isotopic core circles once with the same sign. The multitwist formula now yields \(N_A\alpha=\pm m\gamma\). Thus \(\gamma\in\operatorname{im}N_A\) is the unique lift of \(j\gamma\) in that image, and \(\kappa_\gamma=0\). By Theorem~\ref{thm:local-main}, its time period cannot be a nonzero constant.

For completeness, let \(\phi_t\) be the local flow at a real isochronous center \(p\) of period \(T_0\). Then \(\phi_{T_0}=\id\) near \(p\), so \(\exp(T_0DX_H(p))=\id\). If the Hessian were singular, the traceless matrix \(DX_H(p)\) would be nilpotent and the exponential identity would force it to vanish. The map
\[
 z\longmapsto T_0^{-1}\int_0^{T_0}\phi_t(z)\,\mathrm{d}t
\]
would then have identity derivative at \(p\) while being constant on each nearby orbit, contradicting local invertibility. Thus the Hessian is nonsingular and, since \(p\) is a center, definite.

After a change of sign if necessary, the center \(p\) is a minimum of \(H\), and complex conjugation interchanges the two local branches. By the first assertion they lie on distinct components, defined by conjugate irreducible polynomials \(P,\overline P\). Both occur with multiplicity one and together account for the order of vanishing of \(H-H(p)\) at \(p\). Hence \(H-H(p)=P\overline P R\) with \(R\) real and \(R(p)\ne0\). The positive definite quadratic part at the minimum forces \(R(p)>0\).
\end{proof}

\begin{proof}[Proof of Proposition~\ref{prop:real-ovals}]
We first show that all the irreducible components of a generic complex fiber have the same degree. Choose an affine line whose direction is not a zero of \(H_d\). The restriction of \(H\) to this line has degree \(d\). After deleting its critical values from \(B\), the line meets each fiber transversely in \(d\) points, none at infinity. By B\'ezout's theorem, the number of these points on a component equals its degree. This number is unchanged as we continue the component along any path in the smaller base. On the other hand, the inverse image of the resulting base under \(H\) is a nonempty Zariski open subset of \(\C^2\), hence connected. Monodromy therefore permutes the components of the smooth fiber transitively. Their common degree divides \(d\) and is consequently odd.

Let \(\gamma\) be an oval of a generic real level and let \(S\) be the component of \(S_h\) containing it. Complex conjugation preserves \(S\), since it fixes \(\gamma\) pointwise. The pullback to \(S\) of the line at infinity is a conjugation-invariant divisor of odd degree. Its nonreal points occur in conjugate pairs of equal multiplicity, so at least one point of \(S\) at infinity is real.

If \(\gamma\) separated \(S\), conjugation would interchange the two components of \(S\setminus\gamma\), since it interchanges the two local sides of \(\gamma\). This would leave no fixed point off \(\gamma\), contrary to the existence of the real point at infinity. For this observation on real curves, see also H\"agg and Shapiro (\cite[\S5.1, proof of Corollary~1.3]{HaggShapiro}).

At a real isochronous center, a small oval represents the vanishing cycle. Since the oval is nonseparating, \(j\gamma\ne0\). The assertions about its compact orbit and its period now follow from Theorems~\ref{thm:orbit-intersections} and~\ref{thm:local-main}, respectively.
\end{proof}

\subsection{A multiple real direction at infinity}\label{subsec:proof-odd-degree}

\begin{proof}[Proof of Theorem~\ref{thm:odd-degree}]
By Theorem~\ref{thm:boundary}, some puncture orbit has a residue sum with nonzero imaginary part at a nearby real regular energy. By \eqref{eq:newton-inequality} and \eqref{eq:time-form-puiseux} (see also \cite[\S4, proof of Theorem~1.2]{DongLiuYang}), every pole lies over a zero of \(H_d\) of multiplicity at least \(d/2\). Since \(d\) is odd, this zero has multiplicity \(r>d/2\), so it is unique and real. It remains to rule out \(d=2r-1\).

Suppose \(d=2r-1\) and place the distinguished direction at \([0:1:0]\) by a real linear change of determinant one. All poles lie over this direction. If it supported only one puncture, the residue theorem on its compact component would force the residue there to vanish. Hence it supports at least two punctures, and each intersection multiplicity \(p_i\) with the line at infinity satisfies \(p_i<r\). By inequality \eqref{eq:newton-inequality}, the first moving index \(n_i\) on each branch satisfies
\[
 n_i\ge\left\lceil\frac{(2r-1)p_i}{r}\right\rceil=2p_i,
\]
where \(\lceil x\rceil\) is the least integer at least \(x\). Thus a nonzero residue requires \(n_i=2p_i\). An orbit with a nonreal residue sum necessarily contains a puncture with nonreal residue. Fix a puncture \(q_*\) with nonreal residue in that orbit and denote its intersection multiplicity with the line at infinity by \(p\). The trace calculation in Section~\ref{sec:newton-puiseux} excludes a nonlinear first moving Newton polynomial on this orbit. Thus \(\Psi\) is linear and the residue is constant. The conjugate \(\bar q_*\) is a distinct puncture over the same direction, with the same multiplicity \(p\).

For an unramified puncture (\(p=1\)), the reality of its residue can be tested directly on the coefficients of \(H\). Write \(k=\deg_y H\). The Hessian is definite at the center, so \(k\ge2\). The coefficient of \(x^ry^{d-r}\) in \(H_d\) is nonzero, hence \(k\ge d-r=r-1\). In particular, \(3k+2>d\).

The expansion in powers of \(y\) is \(H=\sum_{j=0}^k h_j(x)y^j\). On the selected branch, \(x=X/Z=a+b(h)Z+O(Z^2)\) with \(a\) constant. With \(p=1\) and \(n=2\), equation~\eqref{eq:newton-first} shows that \(H(a+uZ,Z^{-1})=Z^{-d}f_0(aZ+uZ^2,Z)\) contains no negative powers of \(Z\).
The term \(h_j^{(m)}(a)u^mZ^{m-j}/m!\) is the only contribution of its bidegree in \(u,Z\). Thus \((x-a)^j\) divides \(h_j\) for every \(j\), and the constant coefficient in \(Z\) is
\[
 \Psi(u)=\sum_{j=0}^k \frac{h_j^{(j)}(a)}{j!}\,u^j .
\]
Since \(\Psi\) is linear and \(k\ge2\), we also have \(h_k^{(k)}(a)=0\). Thus \((x-a)^{k+1}\) divides \(h_k\). If \(a\) were nonreal, its conjugate would have the same multiplicity and \(2(k+1)\le\deg h_k\le d-k\), contradicting \(3k+2>d\). The number \(a\) and hence the coefficients of \(\Psi\) are real. Writing \(\Psi(u)=c_1u+c_0\) with \(c_0,c_1\in\R\) and \(c_1\ne0\), we obtain \(b'(h)=1/c_1\). Since \(p=1\), formula~\eqref{eq:residue-coefficient} makes the residue of \(q_*\) equal to \(-1/c_1\), a real number. The selected puncture has nonreal residue, so it must be ramified.

For \(p\ge2\), fix one phase of the primitive parameter \(Z=s^p\) at \(q_*\). We denote the corresponding Puiseux root in the coordinate \(X=x/y\) by
\[
 X_*(s,h)=\rho(s)+b(h)s^{2p}+O(s^{2p+1}),\qquad f_h(X_*(s,h),s^p)=0.
\]
The other \(p-1\) phases of the same puncture count as other roots, as do the phases of its conjugate. To compare them, we compute \(\partial_X f_h\) on the selected root in two ways. In the product factorization, differentiation removes the factor \(X-X_*\) and leaves a unit times the product of the differences \(X_*-X_i\). The order of each difference is the first exponent at which the two expansions disagree, so the order of the derivative is the sum of their orders of contact. We can also compute this sum exactly by differentiating in \(h\). Since \(\deg\Psi=1\), the root count in Section~\ref{sec:newton-puiseux} implies \(\operatorname{ord}_s(X_*-X_i)<2p\) for every other root \(X_i\) approaching the same direction, with rational orders understood on a common Puiseux cover. The other \(p-1\) phases of the selected puncture and the \(p\) phases of its conjugate have integral exponents in \(s\). Their \(2p-1\) contact orders are thus at most \(2p-1\). Adding these bounds in the product formula, with the remaining contacts bounded by \(2p\), we obtain
\[
 \operatorname{ord}_s f_{h,X}(X_*,s^p)
   =\sum_{i\ne *}\operatorname{ord}_s(X_*-X_i)
   \le 2p(r-1)-(2p-1).
\]
At fixed \(s\), the identity \(f_0(X_*,s^p)=hs^{dp}\) implies \(f_{h,X}(X_*,s^p)\partial_hX_*=s^{dp}\). Since \(\partial_hX_*\) has order \(2p\), the left-hand side of the displayed inequality is \(p(d-2)=2p(r-1)-p\). This exceeds the upper bound for \(p\ge2\). We have excluded \(d=2r-1\), proving \(r\ge(d+3)/2\).
\end{proof}
\section{Further results}\label{sec:consequences}

\subsection{Period coordinates for a differential with one zero}

For a nonzero meromorphic differential \(\omega\) on a smooth compact curve \(S\), write \(\mathcal P^{\omega}\) for its poles and \(\mathcal Z\) for its zeros. Suppose the pointed curve is stable, as it is in the proposition below. In a stratum where the orders of the zeros and poles are fixed, periods are taken over the relative homology group
\[
 \mathcal{H}_1(S\setminus\mathcal P^{\omega},\mathcal Z;\Z).
\]
Its classes can be represented by closed curves avoiding the poles and by paths between zeros. After the zeros, poles and homology basis are marked locally, integration over this basis supplies local coordinates, including in the presence of higher-order poles (\cite[Corollary~2.3 for \(k=1\)]{BainbridgeChenGendronGrushevskyMoellerK}). Forgetting the local marking amounts locally to taking the quotient by a finite stabilizer. For the corresponding canonical-divisor locus on pointed curves, see \cite{BaeHolmesPandharipandeSchmittSchwarz}.

When \(S\) is connected and \(\mathcal Z\) consists of a single point, the map \(\mathcal{H}_0(\mathcal Z;\Z)\to\mathcal{H}_0(S\setminus\mathcal P^{\omega};\Z)\) is an isomorphism. The exact sequence of the pair then identifies the relative group above with \(\mathcal{H}_1(S\setminus\mathcal P^{\omega};\Z)\). In this case the absolute periods alone determine the marked differential locally.

\begin{proposition}[One-zero obstruction]\label{prop:one-zero}
Suppose the generic compact fiber is connected of genus \(g\ge1\) and the monodromy orbit of a Morse vanishing cycle \(\gamma\) projects to a spanning set of \(V\). If the zero divisor of the generic time differential is supported at a single point and the locally labeled residue germs span a complex vector space of dimension at most one, then \(I_\gamma\) cannot be a nonzero constant. The residue condition holds, in particular, if at most two punctures have generically nonzero residue.
\end{proposition}

\begin{proof}
On the one-zero stratum, constancy of the absolute periods forces the marked differential to be locally constant. We show that a nonzero constant vanishing-cycle period would have precisely this effect, although the center neck leads to compact monodromy of infinite order.

If $I_\gamma$ is a nonzero constant, the boundary representation in
Theorem~\ref{thm:boundary} puts a nonzero constant in the span of the
residue germs. The dimension bound then forces every residue germ
to be constant. Thus all periods on $K$ and on $W$ are locally constant.
Since $jW=V$, these two subspaces span $A$.

We restrict first to the open set $B^\circ\subset B$ obtained by omitting the finitely many energies at
which the generic orders of zeros and poles change. A connected finite unramified cover of $B^\circ$ labels the poles $\mathcal P^{\omega}_h$ individually. The unique zero already defines a section. Filling
the punctures outside $\mathcal P^{\omega}_h$ yields a surjection from affine
homology to $\mathcal{H}_1(S_h\setminus\mathcal P^{\omega}_h;\Q)$. The periods of a locally
marked basis are therefore constant. Since they are local coordinates,
the family of marked differentials is locally isomorphic to a fixed
one. In these local trivializations the transition maps take values in
the automorphism group of that differential with its marked points.
The group is finite for genus at least two and also in genus one,
where the marked zero fixes the origin for the group law. Compact
monodromy on the cover thus has finite image. The same holds over
$B^\circ$, since the cover is finite, and over $B$, since deleting
finitely many points induces a surjection on fundamental groups.

Since $g\geq1$ and the orbit of $j\gamma$ spans $V$, we have $j\gamma\ne0$.
By nondegeneracy of the intersection pairing, there is a class $v\in V$ with $\langle v,j\gamma\rangle\ne0$. In a marked semistable
model retaining the center neck, the compact variation satisfies
\[
 \sigma \langle v,N_Vv\rangle
   =\sum_e n_e\langle v,\delta_e\rangle^2>0,
\]
where $n_e$ and $\delta_e$ are the thickness and compact vanishing class of
the neck $e$, respectively, and $\sigma\in\{1,-1\}$ is the common
intersection sign. Thus $\id_V+N_V$ has infinite order, which is a contradiction.
For the last assertion, the residue theorem on each smooth compact fiber forces the sum of all residues to vanish. If only two can be nonzero, their germs after local labeling have the form \(r(h),-r(h)\) and therefore span at most one complex dimension.
\end{proof}

\subsection{Ramification and contact over a multiple direction}

The bound \(rn_i\ge dp_i\) restricts where a nonzero residue can occur. Passing to a common parameter for the branches yields a second restriction, since the derivative of the fiber equation records their total order of contact. The resulting inequality involves only the multiplicities at the chosen direction.

\begin{theorem}[A ramification bound for single-valued periods]\label{thm:ramification}
Suppose \(H\in\C[x,y]\) has degree \(d\ge3\) and a linear factor of \(H_d\) has multiplicity \(r>d/2\). On the normalization of a generic fiber, the punctures over the corresponding direction have intersection multiplicities \(p_1,\ldots,p_s\) with the line at infinity. With these multiplicities write
\[
 e=2r-d,\qquad \sum_{i=1}^s p_i=r,\qquad
 m_0=\operatorname{lcm}(p_1,\ldots,p_s).
\]
If $r>e m_0+1$, then every single-valued time period on the regular base is
identically zero. In particular, a Morse vanishing-cycle period cannot
be a nonzero constant.
\end{theorem}

\begin{proof}
Every other direction has multiplicity at most \(d-r<d/2\), so no pole lies over it by \eqref{eq:newton-inequality} and \eqref{eq:time-form-puiseux}. We work at the indicated direction in the coordinates of Section~\ref{sec:newton-puiseux}.
If $n_i$ denotes the first energy-dependent exponent in the primitive
Puiseux series of the $i$-th puncture, the estimate $rn_i\geq dp_i$ of
Section~\ref{sec:newton-puiseux} and $ep_i\leq e m_0<r$ imply $n_i\geq2p_i$.
Thus all poles are simple, and a nonzero residue requires
$n_i=2p_i$. On the common cover $Z=t^{m_0}$ the coefficients of all
Weierstrass roots below order $2m_0$ are independent of the energy.

If a complete orbit had nonzero residue sum, its first moving Newton polynomial would be linear by the trace calculation in Section~\ref{sec:newton-puiseux}. Choose a phase of one puncture in that orbit and write \(X_*(t,h)\) for its root on the common cover. Every other root differs from it by order at most \(2m_0-1\). Evaluating \(f_{h,X}=\partial_X f_h\) at this root, the product formula yields
\[
 \operatorname{ord}_t f_{h,X}(X_*,t^{m_0})\le (r-1)(2m_0-1).
\]
But \(f_0(X_*,t^{m_0})=ht^{dm_0}\) and \(\operatorname{ord}_t\partial_h X_*=2m_0\). Differentiation in \(h\) therefore puts the order of this same derivative at \(m_0(d-2)\), which exceeds the bound by \(r-em_0-1>0\). Every complete residue sum vanishes, as does every single-valued period by Theorem~\ref{thm:boundary}.
\end{proof}

\begin{corollary}[Constant orbit sums]\label{cor:constant-traces}
Retain the notation of Theorem~\ref{thm:ramification} and assume only that \(r>d/2\) and
$ep_i<r$ for every $i$. Then every globally single-valued time period
is constant.
\end{corollary}

\begin{proof}
Every branch with a nonzero residue has first moving exponent $2p_i$,
as above. Section~\ref{sec:newton-puiseux} makes its complete residue sum
either zero or constant. Theorem~\ref{thm:boundary} expresses the
period as a fixed linear combination of these sums.
\end{proof}

\subsubsection{A sharper inequality for a real center}

We first record the part of the odd-degree argument that rules out an unramified puncture with nonreal residue.

\begin{lemma}[An unramified branch in a real direction]\label{lem:unramified}
Let \(H\in\R[x,y]\) have total degree \(d\), and suppose that \(k=\deg_y H\) satisfies \(k\ge2\) and \(3k+2>d\). Consider a puncture over $[0:1:0]$ with $p=1$ whose first moving coefficient occurs at $Z^2$. If its Newton polynomial $\Psi$ in \eqref{eq:newton-first} is linear, then its residue is real.
\end{lemma}

\begin{proof}
The unramified-branch calculation in the proof of Theorem~\ref{thm:odd-degree} applies under the stated degree assumption. The coefficient of $Z^0$ after substituting $x=a+uZ$ and $y=Z^{-1}$ is the linear Newton polynomial. Its linearity forces $(x-a)^{k+1}$ to divide the leading $y$-coefficient of $H$. If $a$ were nonreal, conjugation would force $2(k+1)\le d-k$. Thus $a$ is real, the Newton polynomial has real coefficients, and its residue is real by \eqref{eq:residue-coefficient}.
\end{proof}

\begin{theorem}[A contact inequality for real isochronous centers]\label{thm:phase}
Suppose \(H\in\R[x,y]\) has odd degree \(d\) and a real direction of
$H_d$ has multiplicity $r>d/2$. With the notation of
Theorem~\ref{thm:ramification}, suppose that $ep_i<r$ for all $i$ and
$r>2e-2$. If $H$ has a real Morse isochronous center, then there is a
nonreal puncture whose conjugate is distinct and whose intersection
multiplicity $q$ satisfies $q\geq2$. With the sums taken over the
punctures at the indicated direction, define
\[
 m_1(q)=\sum_{q\nmid p_i}p_i,\qquad
 m_2(q)=\sum_{p_i=q}p_i,\qquad
 m_3(q)=\sum_{\substack{q\mid p_i\\p_i>q}}p_i .
\]
Then
\begin{equation}\label{eq:phase-ineq}
 m_1(q)+m_2(q)-1+\left(1-\frac1q\right)m_3(q)\leq eq .
\end{equation}
\end{theorem}

\begin{proof}
By the estimate used in Corollary~\ref{cor:constant-traces}, a nonzero residue comes from a first moving term of order $2p_i$. The real trace identity of
Theorem~\ref{thm:boundary} supplies a complete orbit with nonreal
residue sum at a real regular energy near the center. At least one puncture in that orbit has nonreal residue at this energy.
Its conjugate is distinct and has the same intersection multiplicity,
which we denote by $q$. The Newton polynomial is linear by
Section~\ref{sec:newton-puiseux}.

To exclude $q=1$, we take real coordinates in which the direction is $[0:1:0]$ and write $H(x,y)=\sum_{j=0}^k h_j(x)y^j$, with
$k=\deg_y H$. The top form contains a nonzero multiple of $x^ry^{d-r}$, so $k\geq d-r=r-e$. Also $k\geq2$,
since the Hessian could not be definite at a real Morse center if
$H_{yy}$ were identically zero. Since $r>2e-2$, these bounds imply $3k+2>d$.
Lemma~\ref{lem:unramified} would make the residue real if $q=1$.

In the primitive parameter $Z=s^q$, the selected root has the expansion
\[
 X_*(s,h)=\sum_{j<2q}c_js^j+b(h)s^{2q}+O(s^{2q+1}),\qquad
 \mathcal J=\{j<2q:c_j\ne0\}.
\]
The $c_j$ are independent of $h$. Linearity of the Newton polynomial
and Section~\ref{sec:newton-puiseux} imply that no other root has the same
prefix through order $2q$. Consequently,
\begin{equation}\label{eq:phase-gcd}
 \gcd(\{q\}\cup \mathcal J)=1.
\end{equation}
Indeed, if a common divisor were greater than one, a nontrivial
$q$-th root of unity would fix all the displayed terms. The rotated
primitive series would be a second root in the same cluster.

We estimate the orders of contact of the other Weierstrass roots
with $X_*$. If $q\nmid p_i$, then by~\eqref{eq:phase-gcd} there is an
index $j\in \mathcal J$ with $q\nmid jp_i$. On the common cover
$Z=t^{\operatorname{lcm}(q,p_i)}$, the $i$-th Puiseux series cannot
contain the selected term of $s$-order $j$, since $jp_i/q$ is not an
integer. All $p_i$ roots therefore have contact at most $2q-1$,
with order measured in $s$. When $p_i=q$, the orders are integral
in $s$, and all roots except $X_*$ again have contact at most $2q-1$.

Finally suppose $p_i=q\ell>q$, and use $Z=\tau^{q\ell}$ with
$s=\tau^\ell$. The $q\ell$ roots of this puncture arise from the
$q\ell$ parameter phases. If two phases match all the nonzero
coefficients in the fixed prefix of $X_*$, their ratio $\xi$ satisfies
$\xi^{j\ell}=1$ for every $j\in \mathcal J$ and $\xi^{q\ell}=1$.
By \eqref{eq:phase-gcd} we must then have $\xi^\ell=1$. Thus at
least $p_i(1-1/q)$ roots have contact at most $2q-1$. For the remaining
roots we use the bound $2q$.

Summing the contact orders in the product for $f_{h,X}$, as in Theorem~\ref{thm:ramification}, we obtain
\[
 \operatorname{ord}_s f_{h,X}(X_*,s^q)
 \leq 2q(r-1)-\left[m_1(q)+m_2(q)-1+\left(1-\frac1q\right)m_3(q)\right].
\]
The order is also determined by $f_{h,X}(X_*,s^q)\partial_h X_*=Z^d$, namely
$q(d-2)=2q(r-1)-eq$. Comparing the two proves~\eqref{eq:phase-ineq}.
\end{proof}

\subsubsection{A cancellation criterion for higher-order poles}

The contour in Section~\ref{subsec:proof-global}
encloses all roots sharing the fixed prefix. The next criterion measures how quickly the remaining roots escape in the rescaled coordinate. A lower bound on this rate forces the bounded roots to contribute zero to the residue sum.

\begin{proposition}[Separation of the other roots]\label{prop:higher-poles}
At a puncture of a generic fiber, use the expansion $X=\rho+s^n u$, $Z=s^p$ and
write the resulting equation as
\[
 E(s,u;h)=\Psi(u)-h+\sum_{j\geq1}s^j E_j(u)=0.
\]
Suppose that $\ell=\deg \Psi\geq2$ and set $k=2p-n$. For each Puiseux
root $v$ of $E$ diverging as $s\to0$, set
$\sigma_v=-\operatorname{ord}_s v>0$. Let $\sigma$ be the minimum
of the $\sigma_v$, with $\sigma=+\infty$ when all roots are bounded.
If $k<(\ell-1)\sigma$, the time residues sum to zero over the
complete orbit of this puncture. The criterion allows $k>0$, when the
time form at the puncture has a pole of order $k+1$.
\end{proposition}

\begin{proof}
For $k<0$ the time form is regular at every puncture in the orbit.
We may therefore assume $k\geq0$. At a regular energy for which $\Psi(u)=h$ has simple roots, denote the bounded roots by $u_1(s),\ldots,u_\ell(s)$.
The Puiseux factorization has the form
\[
 E(s,u;h)=\upsilon(s)\prod_{i=1}^\ell(u-u_i(s))\prod_v(1-u/v(s)),
\]
where $\upsilon(s)$ has order zero, as is seen by taking the limit
$E(0,u;h)=\Psi(u)-h$. Each factor $1-u/v(s)$ contributes order at least
$\sigma$ whenever its $u$-term is chosen. Thus the coefficient of
$s^j$ has $u$-degree at most $\ell+j/\sigma$, with $1/\infty=0$.

A fixed circle enclosing the roots of $\Psi(u)=h$ in the $u$-plane encloses precisely the bounded roots for small $s$, and the contour
integral of $\mathrm{d}u/E$ divided by $2\pi \mathrm{i}$ equals
$\sum_{i=1}^\ell 1/E_u(s,u_i;h)=\sum_{i=1}^\ell\partial_h u_i$.
Expand the integrand in $s$, uniformly on the circle. Each contribution
to its coefficient of $s^k$ is, up to sign, a differential of the form
\[
 \frac{E_{j_1}(u)\cdots E_{j_a}(u)}{(\Psi(u)-h)^{a+1}}\,du,
 \qquad j_1,\ldots,j_a\geq1,\qquad j_1+\cdots+j_a=k,
\]
where the empty product is allowed for $k=0$. By the degree estimate the rational coefficient decays at infinity to order at least $\ell-k/\sigma>1$. Hence the residue at infinity is zero, and all
finite poles lie inside the circle. It follows that
$[s^k]\sum_i\partial_h u_i=0$. By the time-form expansion and Section~\ref{sec:newton-puiseux},
this coefficient is a fixed nonzero multiple of the complete
time-residue sum. The identity extends by analytic continuation over the regular base.
\end{proof}

\subsection{Vanishing of complete traces in composite pencils}

In the two families below, the trace of the time differential under
projection to the $y$-line, obtained by summing over inverse sheets,
is zero. This yields an orbitwise vanishing
result for the residues and hence for globally single-valued periods.
The real quadratic-like
members of the first family belong to the class studied in \cite{ChristopherGrauVilladelprat}.

\begin{corollary}[Cancellation in composite pencils]\label{cor:composite}
Consider the Hamiltonian defined by five polynomials \(P,\phi,\psi,\chi,\nu\in\C[t]\),
\[
 H(x,y)=P\bigl(\phi(x)\psi(y)+\chi(y)\bigr)+\nu(y),
\]
where \(N_P=\deg P\ge1\), \(k=\deg\phi\ge1\) and \(m=\deg\psi\ge1\). Suppose either
\begin{enumerate}
 \item[(i)] $k=1$ and $N_P\geq2$, or
 \item[(ii)] $k\geq2$, $m>k$, $\deg \chi\leq k+m$ and
                $\deg \nu<N_P(k+m)$.
\end{enumerate}
Then the sum of the time residues on each complete puncture orbit
is zero. Consequently every globally single-valued time period
is identically zero. In particular, no Morse point of either family
has a nonzero constant vanishing-cycle period.
\end{corollary}

\begin{proof}
Introducing the intermediate variable \(u=\phi(x)\psi(y)+\chi(y)\), we compute the trace by summing successively over the inverse branches of two polynomials. When \(\phi\) is linear, its coefficients can be
absorbed into $\psi$ and $\chi$, so that $u=x\psi(y)+\chi(y)$.
In these coordinates the fiber equation separates and the area form
is $\mathrm{d}u\wedge \mathrm{d}y/\psi(y)$. In either case, away from the critical points
of the projections we have
\begin{equation}\label{eq:composite-time}
 P(u)=h-\nu(y),\qquad \phi(x)=\frac{u-\chi(y)}{\psi(y)},\qquad
 \omega_h=\frac{\mathrm{d}y}{\psi(y)P'(u)\phi'(x)} .
\end{equation}
For a polynomial $Q$ of degree at least two and a regular value $v$,
the inverse roots $\xi$ of $Q$ satisfy
\begin{equation}\label{eq:inverse-trace}
 \sum_{Q(\xi)=v}\frac1{Q'(\xi)}=0.
\end{equation}
Indeed, the summands are
the finite residues of $\mathrm{d}\xi/(Q(\xi)-v)$,
whose residue at infinity vanishes. Summing the differential
in~\eqref{eq:composite-time} first over the inverse roots of $\phi$ and
then over those of $P$, we obtain zero. For $k\geq2$ the inner sum
vanishes by~\eqref{eq:inverse-trace}. For $k=1$ the derivative
$\phi'$ is constant and the outer sum vanishes.

Consider a zero $a$ of $\psi$, of multiplicity $j$ and leading Taylor
coefficient $\beta\ne0$. For generic $h$, the $N_P$ roots $u_0$ of
$P(u_0)=h-\nu(a)$ are simple and distinct from $\chi(a)$. Write \(a_k\) for the leading coefficient of \(\phi\). The integers \(n=k/g\) and \(p=j/g\), where \(g=\gcd(k,j)\), are relatively prime. At the punctures over $a$ and $u_0$,
use $y-a=s^n$ and $x=s^{-p}\xi(s)$. After cancelling the pole in
the second equation of~\eqref{eq:composite-time}, its leading term is
\[
 \xi(0)^k=\frac{u_0-\chi(a)}{a_k\beta}.
\]
Each simple root extends uniquely to a convergent lift. Because
$n$ and $p$ are coprime, the parameter phases identify exactly the
leading values that differ by an $n$-th root of unity. Thus the
$g$ punctures over $u_0$ are distinguished by $w=\xi(0)^n$.
As the energy varies, the $N_P g$ punctures over $a$ form a single
orbit, since they are the inverse branches of the connected
polynomial cover
\begin{equation}\label{eq:composite-cover}
 h=P\bigl(\chi(a)+a_k\beta w^g\bigr)+\nu(a)
\end{equation}
of degree $N_P g$. The integral of the sheet sum over a small circle
about $a$ equals the integral of $\omega_h$ over its full inverse
image, counting one positive circle about each puncture. The sheet
sum is zero, so the complete residue sum over $a$ is zero.

In case (i), the change $(x,y)\mapsto(u,y)$ is biregular where
$\psi(y)\ne0$, and the other punctures lie over $y=\infty$. If
$\deg \nu>0$, write $-b$ and $-\ell$ for the orders of $y$ and
$u$ at one such puncture. Then $N_P \ell=b\deg \nu$, with $b,\ell\geq1$, and
\[
 \operatorname{ord}\omega_h=b(m-1)+\ell(N_P-1)-1\geq0.
\]
If $\nu$ is constant, the generic fiber has $N_P$ components, indexed
by the inverse roots $u_0$ of $P(u_0)=h-\nu$. Each has one puncture
over $y=\infty$, and these form one orbit. On each component
$\omega_h=\mathrm{d}y/(\psi(y)P'(u_0)\phi')$, and the residue sum for this orbit also vanishes by~\eqref{eq:inverse-trace}.

In case (ii), $d=N_P(k+m)$ and the leading form is
\[
 H_d=\operatorname{lc}(P)y^{m N_P}
       \bigl(a_k\operatorname{lc}(\psi)x^k+c_{k+m}y^k\bigr)^{N_P},
\]
where $\operatorname{lc}$ denotes the leading coefficient and
$c_{k+m}$ is the coefficient of $y^{k+m}$ in $\chi(y)$.
Every direction other than $[1:0:0]$ has multiplicity at most
$kN_P<d/2$, so the time form is regular there by Section~\ref{sec:newton-puiseux}. The direction $[1:0:0]$ has multiplicity $mN_P$.
Each of the $N_P g$ punctures over a zero $a$ of $\psi$ has intersection
multiplicity $p=\operatorname{ord}(1/x)$ with the line at infinity.
Their sum over all zeros of $\psi$ is $N_P\sum_a j_a=N_P m$, where \(j_a=\operatorname{ord}_a\psi\), accounting for
all punctures in this direction. The period assertions now follow from Theorem~\ref{thm:boundary}.
\end{proof}

\section{Examples}\label{sec:examples}

We begin with the hypothesis at infinity in Corollary~\ref{cor:unibranch}, then illustrate the period and multiplicity theorems on three further pencils.

\subsection{An isochronous center and a vanishing cycle at infinity}\label{subsec:elliptic-example}

The center in \cite[Example~3.23]{CimaManosasVilladelprat} has a nonseparating vanishing cycle, and its complex affine critical level contains additional singular points. To see the first assertion, complete the square in the equation of that example and remove a square factor. In the normalization of \cite{CimaManosasVilladelprat} the resulting double cover is
\[
 w^2=(x^2+2)\bigl(h(x^2+1)^2-x^2(x^2+2)\bigr).
\]
For small positive \(h\), four branch points remain off the cut between the two roots near zero, so the complement of the lifted cut is connected. In the original affine equation at \(h=0\) the factor \(x^2+2\) meets the residual curve over both its roots. In the pencil below the center accounts for the entire affine singular locus of its level. The other vanishing cycle can be seen explicitly by following the two sheets of a double cover near infinity. For vanishing cycles at infinity in polynomial fibrations, see \cite{Broughton,SiersmaTibar}, and for a related null-homology criterion for rational first integrals see \cite{MardesicMoserJauslinRousseau}.

Set
\[
 P_-=2x^2+8x+9,\qquad P_+=22x^2+28x+9,\qquad
 q=x(1+x),\qquad d_*=9(1+x)^2-3x^2.
\]
Since \(P_-P_+=d_*^2+8q^2\), the following degree-twelve Hamiltonian admits two equivalent expressions,
\begin{equation}\label{eq:elliptic-H}
 \begin{aligned}
 H_*&=1+2(1+x)P_-d_*\,y+(1+x)^2P_-^3P_+y^2\\
    &=\bigl(1+(1+x)P_-d_*\,y\bigr)^2+
        8\bigl((1+x)P_-qy\bigr)^2.
 \end{aligned}
\end{equation}

\begin{example}[A nonseparating oval at the sole singularity of its affine level]\label{ex:elliptic}
The zero fiber of \(H_*\) has a single singular point in \(\C^2\), at \(p=(0,-1/81)\). This point is a real isochronous Morse center of primitive period \(\pi/(18\sqrt{2})\). Its oval represents a primitive nonzero class on the smooth compact fiber, which has genus one. There is a vanishing cycle \(\eta_\infty\) at infinity such that, with compatible orientations, \(I_{\eta_\infty}=I_\gamma\) as germs at nearby regular energies, where \(\gamma\) is the center oval.
\end{example}

Its zero fiber consists of the graphs
\(1+(1+x)P_-(d_*\pm\mathrm{i}\sqrt8\,q)y=0\), each smooth in
the affine plane. At their intersection \((1+x)P_-y\ne0\),
so \(q=0\). Since \(H_*(-1,y)=1\), they meet only at
\(p=(0,-1/81)\). The first square coordinate has \(y\)-derivative
\(81\) at \(p\). The second square coordinate before the factor
\(\sqrt8\) has \(y\)-derivative zero and \(x\)-derivative \(-1/9\).
Thus \(p\) is a Morse minimum.

On \(H_*=h\), the coordinate \(w=-d_*-(1+x)P_-^2P_+y\) puts the fiber equation and the derivative of \(H_*\) in the form
\begin{equation}\label{eq:elliptic-cover}
 w^2=hP_-P_+-8q^2,\qquad (H_*)_y=-2(1+x)P_-w.
\end{equation}
We evaluate the period by changing variables at the turning points, as in
\cite[Theorem~C]{CimaManosasVilladelprat} and \cite[Proposition~2.2]{ChristopherGrauVilladelprat}.
In the coordinate \(t=x/(1+x)\), the relevant polynomials and the turning-point variable are
\[
 p_\pm(t)=3t^2\pm10t+9,\qquad
 \mathcal W(t)=p_-(t)p_+(t),\qquad u(t)=\frac{t}{\sqrt{\mathcal W(t)}}.
\]
Here \(P_-=(1+x)^2p_-(t)\), \(P_+=(1+x)^2p_+(t)\), and the
square root is positive near zero. For small \(h>0\) the two
turning points near zero correspond to \(t=\pm s\), where
\(u(s)=\sqrt{h/8}\) and \(s>0\). Integrating along the two passages between
them, we find
\[
 I(h)=\int_{-s}^s
       \frac{f(t)\,\mathrm{d}t}{\sqrt{h-8u(t)^2}},
 \qquad
 f(t)=\frac{(1-t)^3}{p_-(t)\sqrt{\mathcal W(t)}}.
\]
Since \((h-8u(t)^2)^{-1/2}\) is even, only the even part of \(f\) contributes to the integral. A direct computation yields
\[
 \frac{f(t)+f(-t)}2
 =\frac{9-t^4}{\mathcal W(t)^{3/2}}=\frac{u'(t)}9 .
\]
Integration in the variable \(v=u(t)\) now yields
\(I(h)=\frac19\int_{-\sqrt{h/8}}^{\sqrt{h/8}}
(h-8v^2)^{-1/2}\,\mathrm{d}v=\pi/(18\sqrt2)\).

For small \(h>0\), the right-hand side of \eqref{eq:elliptic-cover}
has two simple real roots near each of \(0\) and \(-1\). Near each
of these points \(q/\sqrt{P_-P_+}\) has nonzero derivative and takes
the two values \(\pm\sqrt{h/8}\). These are all four branch points, so the
compact double cover has genus one. The center oval lifts the
interval between the two roots near zero. The complement of the
oval is connected, since on the remaining part of the \(x\)-sphere
a loop about either of the other branch points exchanges the
sheets. A path joining the two sides in the complement closes up to a curve
meeting the oval once, so its compact class is primitive
and nonzero.

On the central compact quartic the two components
\(w=\pm\mathrm{i}\sqrt8\,q\) meet transversely at \(0\) and
\(-1\). In the chart \(z=1/x\) their limits of \(z^2w\) are
distinct at \(z=0\), so these are the only nodes.
Both are smoothed by \(h\) since \(P_-P_+\) is nonzero at \(0,-1\).

The node at \(x=-1\) lies at infinity in the original affine coordinates. Indeed, the inverse substitution reads
\[
 y=-\frac{w+d_*}{(1+x)P_-^2P_+}.
\]
As \((x,w)\to(-1,0)\), \(w+d_*\to-3\) and the denominator tends to zero. In particular, the lift of \(|x+1|=|h|^{1/4}\) to the sheet approaching \(w=\mathrm i\sqrt8\,q\) leaves every compact subset of the affine plane as \(h\to0\). The two branch values near \(-1\) are \(O(|h|^{1/2})\) from \(-1\). This circle surrounds both of them and represents one side of the smoothing neck. Orient it counterclockwise in \(x\) and denote its affine class by \(\eta_\infty\).

To compare the periods as germs, remove small fixed disks about \(0\) and \(-1\) from the \(x\)-sphere. On the complement choose the sheet
\[
 w=\mathrm i\sqrt8\,q\left(1-\frac{hP_-P_+}{8q^2}\right)^{1/2},
\]
with the square root near one. The lifts of the two disk boundaries, both taken counterclockwise, represent \(\gamma\) up to orientation and \(\eta_\infty\), respectively. By \eqref{eq:elliptic-cover} the time form on this sheet is \(\omega_h=\mathrm{d}x/(2(1+x)P_-w)\). Its only poles on the complement lie over the two roots \(r\) of \(P_-\). Their residues are constant in \(h\) because \(w(r)=\mathrm i\sqrt8\,q(r)\) on this sheet. The residue theorem therefore makes the sum of the two boundary periods constant. The center period is already constant, so the period at infinity is constant as well.

The limiting differential on the two fixed circles is
\[
 \omega_0=\frac{1}{2\mathrm i\sqrt8}\,
           \frac{dx}{x(1+x)^2P_-}.
\]
At \(0\) its residue is \(1/(18\mathrm i\sqrt8)\). At \(-1\) the pole is double, and \((1/(xP_-))'|_{x=-1}=1/9\), so the residue has exactly the same value. Uniform convergence on the fixed circles determines the signs of the two periods. With the center oval oriented by its flow we obtain the identity of germs
\begin{equation}\label{eq:elliptic-period-at-infinity}
        I_{\eta_\infty}(h)=I_\gamma(h)=\frac{\pi}{18\sqrt2}.
\end{equation}

To see this identity on the marked graph of Theorem~\ref{thm:local-main}, consider the two punctures \((x,w)=(-1,\pm3\sqrt h)\) tending to the second node. The other punctures are the two points over each root of \(P_-\), one point over each root of \(P_+\), and the two points over \(x=\infty\). Indeed, \((w+d_*)(w-d_*)=(h-1)P_-P_+\), so the numerator of the inverse substitution cancels exactly one factor on the sheet \(w=-d_*\) at these roots. All eight points extend to disjoint sections in the smooth locus of the central fiber.

After the base change \(h=s^2\), local coordinates
\(
 u=(w-\mathrm i\sqrt8\,q)/\sqrt{P_-P_+}
\)
and
\(
 v=(w+\mathrm i\sqrt8\,q)/\sqrt{P_-P_+}
\)
satisfy \(uv=s^2\), and the two sections have \(u=v=\pm s\). Resolving this node separates the sections on a rational component with coordinate \(u/s\). The two new necks have thickness one, while the center neck has thickness two. Hence the three edges lie on the triangle of Figure~\ref{fig:weighted-triangle}. Orient its necks as a graph cycle, taking the center neck to represent \(\gamma\). At infinity the neck on the chosen sheet then represents \(-\eta_\infty\). The other is a counterclockwise lift on the opposite sheet, where \(w\) changes sign, so it too has period \(-I_{\eta_\infty}\). Since the cycle space of the triangle is spanned by \((1,1,1)\), its weighted cycle space is spanned by \((2,1,1)\). Thus the relation \eqref{eq:node-period-relation} reads \(2I_\gamma-I_{\eta_\infty}-I_{\eta_\infty}=0\), in agreement with \eqref{eq:elliptic-period-at-infinity}.

\medskip
\noindent\textit{Remark.}
Example~\ref{ex:elliptic} also bears on the criterion proposed in \cite[Theorem~1.2]{DongPreprint}. For all sufficiently small \(h\ne0\), the only poles of \(\omega_h\) are the four points above the roots of \(P_-\) and the two above \(x=-1\). All six poles are simple. Indeed, \(\mathrm{d}x/w\) is regular and nonvanishing at the finite branch points, and the factor \(1/((1+x)P_-)\) vanishes to order three at each point above infinity. At \((-1,\pm3\sqrt h)\) the residues are \(\pm1/(18\sqrt h)\). On the normalization of the zero fiber the two points over \(x=-1\) have double poles with opposite nonzero residues, as computed above. The poles over the roots of \(P_-\) remain simple. Thus the absence of poles with zero residue, even together with uniqueness of the affine singular point on the critical level, does not imply compact null-homology. This conclusion also holds for the projective closure used in \cite{DongPreprint}. Indeed, normalization induces an injection on first homology, since the projective curve is obtained topologically by identifying finitely many points of its normalization. Equivalently, in the exact sequences of the two pairs relative to these finite sets, the relative first homology groups are naturally isomorphic and the absolute groups inject into them.
\subsection{Examples for the period and multiplicity theorems}

\begin{example}[Polynomial time periods of every degree]
By Theorem~\ref{thm:boundary}, every single-valued time period is polynomial in the energy. By computing the residue at a globally marked
puncture in the following rational pencils, we obtain a period of each
prescribed nonnegative degree.

For each integer \(m\ge1\), the substitution \(u=xy^m\) defines the pencil \(H=u+yu^2\).
After interchanging the variables and multiplying the Hamiltonian by \(-1\), we obtain
a specialization of the isotrivial family described by Neumann and Norbury
(\cite{NeumannNorburySimple}). In the first formula of that case take \(P=Q=1\), \(p=k=m\), \(q=m+1\), \(r=2\), \(\beta_1=-1\), \(a_1=1\), and all \(\alpha_j=0\).
For \(h\ne0\), the parameter \(u/h\) identifies this family with the product of the base and \(\mathbb P^1\setminus\{0,1,\infty\}\). Thus the global monodromy is trivial, and polynomiality of the time periods follows from
\cite{MucinoRaymundoRebolloPerdomo} and the Gelfand--Leray derivative of
the polynomial-form period of \(x\,\mathrm{d}y\). We compute one such period
explicitly. If \(h\ne0\),
the relation \(y=(h-u)/u^2\) parametrizes the affine fiber by the \(u\)-sphere
with \(0,h,\infty\) removed. Since \(\mathrm{d}x\wedge \mathrm{d}y=y^{-m}\mathrm{d}u\wedge \mathrm{d}y\),
the time form is
\[
    \omega_h=-\frac{u^{2m-2}\,\mathrm{d}u}{(h-u)^m}.
\]
Its residue at \(u=h\) is
\[
    (-1)^{m+1}\binom{2m-2}{m-1}h^{m-1}.
\]
The positively oriented circle about this globally marked puncture therefore has a time
period of degree \(m-1\).
\end{example}

\begin{example}[A vanishing boundary class on a punctured elliptic curve]
The following elliptic pencil has three punctures. Its boundary homology has rank two, although the local boundary class of the center oval vanishes. The Hamiltonian \(H=\tfrac12((1+x)y^2+x^2(1+2x))\) has a Morse center at the origin with identity Hessian. The two branches of the
critical level belong to the same irreducible component. Indeed,
\(-x^2(1+2x)/(1+x)\) has a simple zero at \(-1/2\) and is
therefore not a square in \(\C(x)\). The coefficients of the
quadratic equation in \(y\) have no common factor.

With \(w=(1+x)y\), the compact model is
\(w^2=(1+x)(2h-x^2(1+2x))\). At \(h=0\) it has a single node
over \(x=0\). The punctures on a nearby smooth fiber are the
point over \(x=-1\) and the two points over \(x=\infty\).
All three extend as distinct marks on its normalization at \(h=0\).
The double cover has four branch points for small positive \(h\).
A loop around the branch point at \(x=-1\) exchanges sheets in the
complement of the center cut, so the center oval has nonzero compact
class. The local variation has image \(\Q\gamma\) by the single
Picard--Lefschetz twist. Hence the lift in
Theorem~\ref{thm:local-main} is \(\gamma\) and
\(\kappa_\gamma=0\), although the punctures generate a
two-dimensional boundary homology. Theorem~\ref{thm:same-component}
excludes isochronicity.
\end{example}

\begin{example}[A degree-seven pencil at the multiplicity threshold]
The multiplicity in Theorem~\ref{thm:odd-degree} is a necessary condition for
isochronicity. In the following degree-seven example the leading form meets
the bound exactly, and the coefficients of the linear and quadratic terms in the period vanish. The
cubic term detects the variation of the period.

Consider the Hamiltonian
\[
    H=\frac{1+xy^2}{2}\bigl(x^2+(y+x^2)^2\bigr).
\]
The origin is a real Morse center with identity Hessian. The highest
homogeneous part is \(H_7=x^5y^2/2\), and its largest factor multiplicity
is \(5=(7+3)/2\). The center period is
\[
    I(h)=2\pi\left(1+5h^3+\frac{225}{4}h^4+O(h^5)\right).
\]
The change of variables \(u=x,\ v=y+x^2\) preserves area. In polar coordinates \(u=t\cos\theta,\ v=t\sin\theta\), the small oval of energy \(h>0\) is given by a radius \(t=t(h,\theta)>0\). If \(\langle f\rangle=(2\pi)^{-1}\int_0^{2\pi} f(\theta)\,\mathrm{d}\theta\), its enclosed area is \(\pi\langle t(h,\theta)^2\rangle\). Thus the period is obtained by averaging the squared radius over the angle and differentiating the area with respect to \(h\), as in the local coefficient algorithm of \cite{BuzziCarvalhoGasull}. Writing \(c=\cos\theta\) and \(s=\sin\theta\), we compute the coefficient of \(h^k\) in \(I(h)/(2\pi)\) by Lagrange inversion of the radial equation. It equals
\[
    2^k\left\langle[t^{2k}]
        (1+t^3cs^2-2t^4c^3s+t^5c^5)^{-k-1}\right\rangle.
\]
For \(k=1,2,3,4\) this yields \(0,0,5,225/4\). Thus the multiplicity
bound of Theorem~\ref{thm:odd-degree} and the vanishing of the first
two period coefficients are compatible with a varying period in
degree seven. In the area-preserving coordinates \(u=x,\ v=y+x^2\),
the nonlinear homogeneous terms of \(H\) have degrees \(5,6,7\),
and the term of degree six is odd in \(v\). Thus the angular averages
of the nonlinear terms of degrees six and eight vanish (the term of
degree eight is absent). The order-two weak center and the increase
of its period near the origin also follow from
\cite{ChenRomanovskiZhang}, and nonisochronicity follows from the criterion
of Cresson and Palafox (\cite{CressonPalafox}). Indeed, the nonlinear terms of the transformed vector field have degrees \(4,5,6\), so their degree-gap criterion applies with \(k=4\) and \(\ell=3\).
\end{example}

\section*{Acknowledgements}
J. Yang is partially supported by the
National Natural Science Foundation of China (No. 12471151).

\end{document}